\documentclass[11pt]{article}
\usepackage{mathdots}
\usepackage{fullpage}
\usepackage{authblk}
\usepackage{natbib}
\usepackage{algorithm}
\usepackage{algpseudocode}
\usepackage{amsmath,amsthm,amsfonts}
\usepackage{amsmath}
\usepackage[subnum]{cases}
\usepackage[most]{tcolorbox}
\usepackage{mathrsfs}
\usepackage{amssymb}
\usepackage{color}
\usepackage{mathrsfs}
\usepackage{empheq}
\usepackage{enumitem}
\usepackage{bm}
\usepackage{multirow}
\usepackage{booktabs}
\usepackage{makecell}
\usepackage{graphicx}
\usepackage{subcaption}
\usepackage{comment}
\usepackage{cases}
\usepackage{appendix}
\usepackage{tikz}
\usetikzlibrary{arrows,shapes}
\usepackage[colorlinks= true, linkcolor=brown, citecolor=blue, urlcolor=black]{hyperref}
\usepackage{cleveref}
\usepackage{marginnote}
\usepackage{diagbox} 
\usepackage{bbm}
\usepackage{empheq}  
\numberwithin{equation}{section}

\theoremstyle{definition}

\newtheorem{theorem}{Theorem}[section]
\newtheorem{lemma}[theorem]{Lemma}

\newtheorem{defn}[theorem]{Definition}

\usepackage{booktabs}
\usepackage{tikz}
\usepackage{pgfplots}
\usetikzlibrary{calc,intersections}

\usetikzlibrary{shapes.geometric, arrows, positioning}
\usetikzlibrary{patterns, arrows.meta}

\tikzset{
	mybox/.style  = {draw, rectangle, minimum width=4cm, minimum height=0.8cm, text centered, text width=4.4cm,   
		font=\normalsize},
	box/.style  = {draw, rectangle, minimum width=2.0cm, minimum height=0.6cm, text centered, text width=3.0cm,   
		font=\normalsize},
	myarrow/.style = {line width=0.2pt, draw=black, -triangle 60, postaction={draw, line width=0.2pt, shorten >=10pt,-}}
}

\tikzstyle{arrow} = [->, >=stealth, -triangle 60]

\allowdisplaybreaks

\makeatletter
\newcommand{\leqnomode}{\tagsleft@true}
\newcommand{\reqnomode}{\tagsleft@false}
\makeatother

\begin{document}
%\maketitle

\title{A Unified Matrix-Representation Approach to the Spectra of Constant-Coefficient Differential Operators on the Half-Line}
\author[2,3]{Jiaqi Liu}
\author[1,2]{Bin Shi\thanks{Corresponding author: \url{binshi@fudan.edu.cn} } }
%\affil[1]{School of Mathematical Sciences, University of Chinese Academy of Sciences, Beijing 100049, China}
\affil[1]{Center for Mathematics and Interdisciplinary Sciences, Fudan University, Shanghai 200433, China}
\affil[2]{Shanghai Institute for Mathematics and Interdisciplinary Sciences (SIMIS), Shanghai 200433, China}
\affil[3]{Research Institute of Intelligent Complex Systems, Fudan University, Shanghai 200433, China}
\date\today

\maketitle

\begin{abstract}
Axial symmetry arises naturally in many areas of physics, including fluid mechanics and quantum mechanics, and often leads to differential equations posed on the half-line. Motivated by such problems, we investigate the spectral properties of constant-coefficient differential operators on the half-line.  Such operators are, in general, nonnormal.  Previous studies have primarily focused on the cases of no boundary conditions and fully homogeneous boundary conditions, with additional results available for specific operators, such as the advection-diffusion operator under the Dirichlet boundary condition. However, a unified theoretical framework for characterizing both the spectrum and the essential spectrum across different classes of boundary conditions has yet to be established. In this paper, we develop such a framework based on matrix representations and the spectral theory of banded Toeplitz operators. Using an orthogonal basis constructed from Laguerre polynomials, we establish the equivalence between the Sobolev spaces associated with different classes of boundary conditions and their sequence-space counterparts. We then invoke basic results from functional analysis to reduce the spectral analysis of the differential operators to that of banded Toeplitz operators. This reduction enables us to characterize both the spectrum and the essential spectrum in a unified manner under no boundary conditions, fully homogeneous boundary conditions,and partially homogeneous boundary conditions, as well as on the dual spaces associated with the latter. The resulting matrix-representation framework also lays the groundwork for numerical computation and the development of a pseudospectral theory for differential operators on the half-line.
\end{abstract}

%\thispagestyle{empty}
%\setcounter{page}{0}
%
%%\newpage
%\tableofcontents
%%\newpage

\section{Introduction}
\label{sec: intro}

Symmetry reductions arise naturally in physical models, particularly in fluid mechanics and quantum mechanics, and often lead to differential operators acting on functions of a radial variable. Notable examples include the radial operators arising in axisymmetric Euler flows with rotation~\citep{guo2023global} and the spherically symmetric formulation of the hydrogen atom~\citep{sakurai:2011quantum}. Such operators act on the half-line $\mathbb{R}_+ = (0, \infty)$, where the presence of an endpoint, coupled with the choice of operator domain, can give rise to nonnormality even for constant-coefficient differential expressions. 
 
To illustrate this phenomenon, we denote the half-line coordinate by $x$ and consider the first-order differential operator $D = d/dx$ on $L^2(\mathbb{R}_+)$ with domain  
\begin{equation}
\label{eqn: h_1}
H^{1} = H^{1}(\mathbb{R}^+) = \left\{ u \in L^2(\mathbb{R}_+)|~ Du \in L^2(\mathbb{R}_+)      \right\}.
\end{equation}
Its adjoint operator is $D^{*} = - d/dx$ with domain 
\begin{equation}
\label{eqn: h_1_0}
H^{1}_{0} = H^{1}_{0}(\mathbb{R}^+) = \left\{ u \in H^1(\mathbb{R}_+) \big |~ u(0) = 0   \right\}. 
\end{equation}
Throughout the reminder of the paper, we work exclusively on $\mathbb{R}_+$ and therefore omit $\mathbb{R}_+$.  Although $D^{*}D$ and $DD^{*}$ share the same formal differential expression $-d^2/dx^2$, their domains differ:  $D^{*}D$ corresponds to the Neumann realization with domain $\{ u \in H^2 | Du(0) = 0 \}$, whereas $DD^{*}$ corresponds to the Dirichlet realization with domain $\{ u \in H^2 | u(0) = 0 \}$. Consequently, $D^{*}D \neq D D^{*}$, and hence $D$ is nonnormal. This elementary example demonstrates that operator domains and boundary conditions matter even in the simplest constant-coefficient setting.

More broadly, nonnormality plays a central role in hydrodynamic stability and the transition to turbulence, with the Orr-Sommerfeld operator serving as the archetypal example.  Nonnormal effects have been identified across a wide range of fluid flows, including boundary layers~\citep{saric2003stability}, Taylor--Couette flow~\citep{hristova2002transient, meseguer2002energy}, supersonic flows~\citep{reshotko2001transient, reshotko2000bluntbody}, atmospheric flows~\citep{farrell1984modal}, and oceanic flows~\citep{moore2002nonnormal}. Understanding the spectral and pseudospectral behavior of the associated operators is therefore essential for identifying the mechanisms that may contribute to instability and the onset of turbulence.

%Non-normality occurs in two distinct settings: in variable-coefficient differential operators, such as the Orr–Sommerfeld operator, and in constant-coefficient differential operators posed on domains with boundaries, such as the half-line $[0, +\infty)$. 

Motivated by this broader interest in the spectral analysis of nonnormal operators, we study constant-coefficient differential operators on the half-line $\mathbb{R}_+$, for which a unified spectral theory is still lacking. Classical spectral theory investigates such operators, and in particular their essential spectra, using tools such as singular sequences; see, for example,~\citet{edmunds2018spectral}.  However, this approach applies only to realizations on Sobolev spaces without homogeneous boundary conditions $H^{n}$, or with full boundary conditions $H_0^{n}$ (see~\Cref{defn: sobolev} for rigorous definitions).  It does not extend to operators subject to partial boundary conditions, a prominent example being the advection-diffusion operator studied in~\citet{reddy1994pseudospectra} and~\citet{trefethen2005spectra},
\begin{subequations}
  \begin{empheq}[left=\empheqlbrace]{align}
    &A u =  D^2u + Du,  \label{eqn: con-diff}\\
    &u(0) = 0,                 \label{eqn: dirichlet}
  \end{empheq}
\end{subequations}
acting on $L^2$ with domain $H^2 \cap H^{1}_{0}$. In that case, the spectrum is instead determined via the numerical range~\citep[Theorem 3]{reddy1994pseudospectra}.  Conversely, this numerical-range approach does not cover the realizations on $H^{n}$ and  $H_0^{n}$  mentioned above, nor does it yield a general characterization of higher-order operators. Thus, our primary motivation is to establish a unified theoretical framework capable of characterizing both the spectra and the essential spectra of constant-coefficient differential operators on $\mathbb{R}_+$ across all boundary conditions, while laying a natural foundation for numerical computation and pseudospectral analysis.

\subsection{Motivation: Lack of a unified theory for the spectra and essential spectra}
\label{subsec: operator-spectrum}

To illustrate the motivation outlined above, we discuss in detail two representative examples. First, within the classical framework of~\citet{edmunds2018spectral}, we consider the first-order differential operator $D$ on the domain $H^{1}$ specified in~\eqref{eqn: h_1} and on the domain $H_0^{1}$ specified in~\eqref{eqn: h_1_0}. Although~\citet{trefethen2005spectra} describe that theorem and the result of~\citet{reddy1993pseudospectra} as covering partial boundary conditions,  both results apply only to full homogeneous boundary conditions. Second, we turn to the spectrum and essential spectrum of the advection-diffusion operator~\eqref{eqn: con-diff} on the intermediate domain $H^2 \cap H^1_0$ , as established in~\citet[Theorem 3]{reddy1994pseudospectra}.

%=========================================================%
\subsubsection{Classical spectral theory for differential operators }
\label{subsubsec: general}

By classical methods, such as the construction of singular sequences (see~\citet[Chapter 9, Corollary 7.4]{edmunds2018spectral}),  the essential spectrum, in the Fredholm sense, is the imaginary axis, 
\begin{equation}
\label{eqn: ess-spectrum-d}
\sigma_{\mathrm{ess}}(D; H^1)  = \left\{ w =  i\xi \in \mathbb{C} \big |~ \mathrm{Im}(\xi) = 0 \right\} =  \left\{ w \in \mathbb{C} \big |~ \mathrm{Re}(w) = 0 \right\},
\end{equation}
whereas its  spectrum of $D$ on the domain $H^{1}$ is the closed left half-plane, 
\begin{equation}
\label{eqn: spectrum-d}
\sigma(D; H^1) = \left\{ w =  i\xi \in \mathbb{C} \big |~ \mathrm{Im}(\xi) \geq 0 \right\} =  \left\{ w \in \mathbb{C} \big |~ \mathrm{Re}(w) \leq 0 \right\}.
\end{equation}
Thus, the essential spectrum coincides with the boundary of the spectrum, as illustrated in~\Cref{fig: parabola}. 
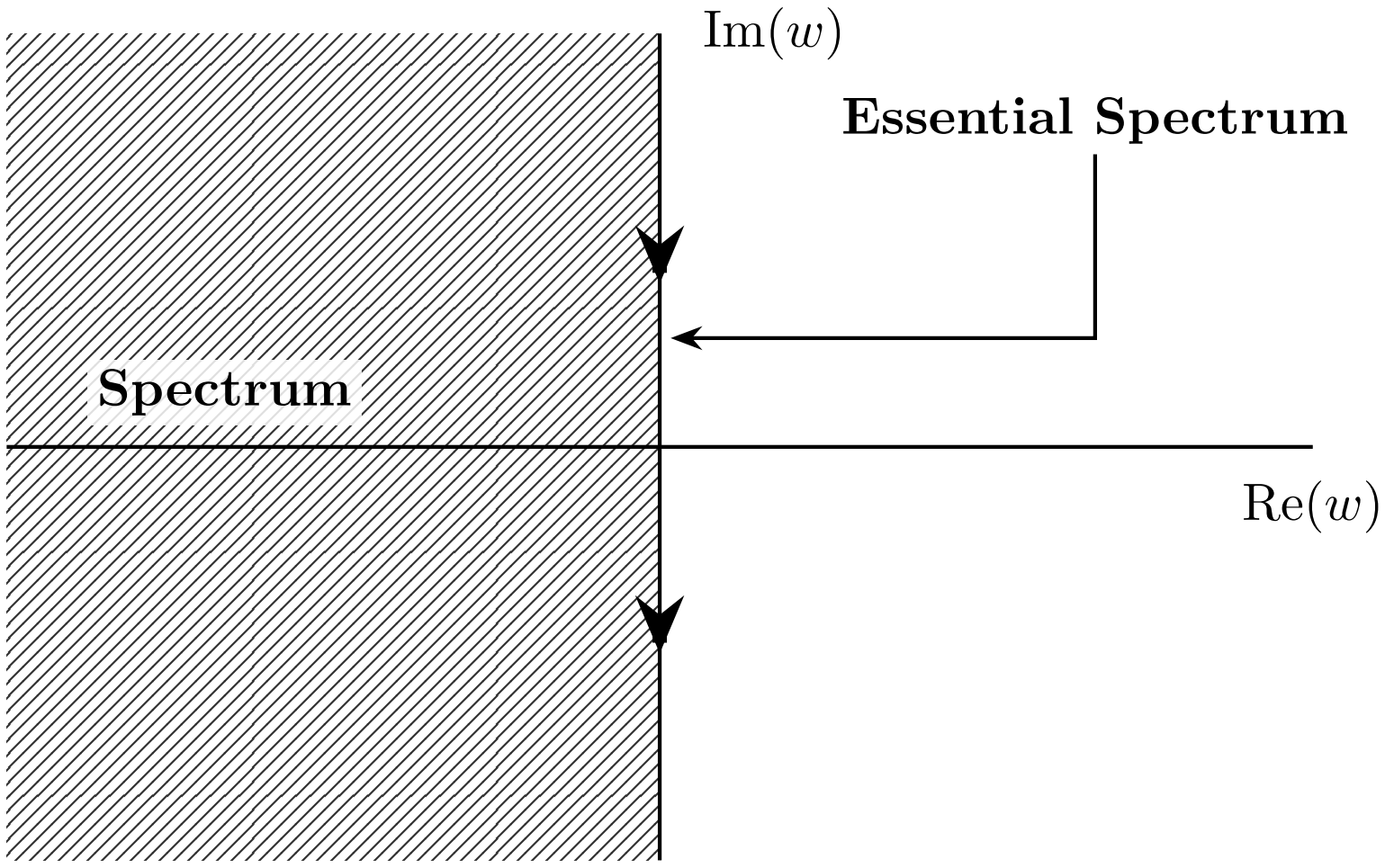
\begin{figure}[htb!]
	\centering

\begin{tikzpicture}[scale=0.8]

    % 1. 绘制左半平面的斜线阴影 (表示 spectrum)
    \fill[pattern=north east lines, pattern color=black!80] (-6, -3.8) rectangle (0, 3.8);

    % 2. 绘制坐标轴 (无箭头)
    \draw[thick] (-6,0) -- (6,0) node[below=3pt] {\(\text{Re}(w)\)};
    \draw[thick] (0,-3.8) -- (0,3.8) node[right=5pt] {\(\text{Im}(w)\)};

    % 3. 添加标注
    \node[font=\bfseries, fill=white, fill opacity=0.85, text opacity=1, inner sep=2pt] (spec_txt) at (-4.0, 0.5) {Spectrum};
    \node[font=\bfseries, fill=white, fill opacity=0.85, text opacity=1, inner sep=2pt] (ess_txt) at (4, 3) {Essential Spectrum};
    \draw[->, thick, >=Stealth] (ess_txt.south) |- (0.1, 1.0);

    % 4. 只要箭头，不要长尾巴
    % 画一段极短的线段，比如长度只有 0.1
    % 并且可以稍微加大箭头尺寸 >={Stealth[length=12pt]}
    \draw[->, line width=3pt, >={Stealth[length=12pt, width=10pt]}] (0, 1.6) -- (0, 1.5);
    \draw[->, line width=3pt, >={Stealth[length=12pt, width=10pt]}] (0, -1.8) -- (0, -1.9);

\end{tikzpicture}

	\caption{The essential spectrum and spectrum of $D$ on $H^1$ in the $w$-plane.  The imaginary axis is the essential spectrum, and the hatched region is the spectrum, namely the closed left half-plane. }
	\label{fig: d}
\end{figure}
%While~\eqref{eqn: spectrum-d}--\eqref{eqn: ess-spectrum-d} identify these spectral sets explicitly, our aim is to explain how they are encoded in the matrix representation of $D$. 

\begin{figure}[htb!]
		\centering
		\begin{tikzpicture}[scale=0.8]
                 % 1. 绘制左半平面的斜线阴影 (表示 spectrum)
                         \fill[pattern=north east lines, pattern color=black!80] (0, -3.8) rectangle (6, 3.8);

                % 2. 绘制坐标轴 (无箭头)
                        \draw[thick] (-6,0) -- (6,0) node[below=3pt] {\(\text{Re}(w)\)};
                        \draw[thick] (0,-3.8) -- (0,3.8) node[right=5pt] {\(\text{Im}(w)\)};

                % 3. 添加标注
                        \node[font=\bfseries, fill=white, fill opacity=0.85, text opacity=1, inner sep=2pt] (spec_txt) at (3.0, 0.5) {Spectrum};
                        \node[font=\bfseries, fill=white, fill opacity=0.85, text opacity=1, inner sep=2pt] (ess_txt) at (-4, 3) {Essential Spectrum};
                        \draw[->, thick, >=Stealth] (ess_txt.south) |- (-0.1, 1.0);

                  % 4. 只要箭头，不要长尾巴
                          % 画一段极短的线段，比如长度只有 0.1
                          % 并且可以稍微加大箭头尺寸 >={Stealth[length=12pt]}
                          \draw[->, line width=3pt, >={Stealth[length=12pt, width=10pt]}] (0, 1.6) -- (0, 1.5);
                          \draw[->, line width=3pt, >={Stealth[length=12pt, width=10pt]}] (0, -1.8) -- (0, -1.9);

                 \end{tikzpicture}
                     \caption{ The spectrum and essential spectrum of $D$ on $H_0^1$ in the $w$-plane. The hatched region is the spectrum, namely the closed right half-plane, and the imaginary axis is the essential spectrum. }
		  \label{fig: d0}
\end{figure}
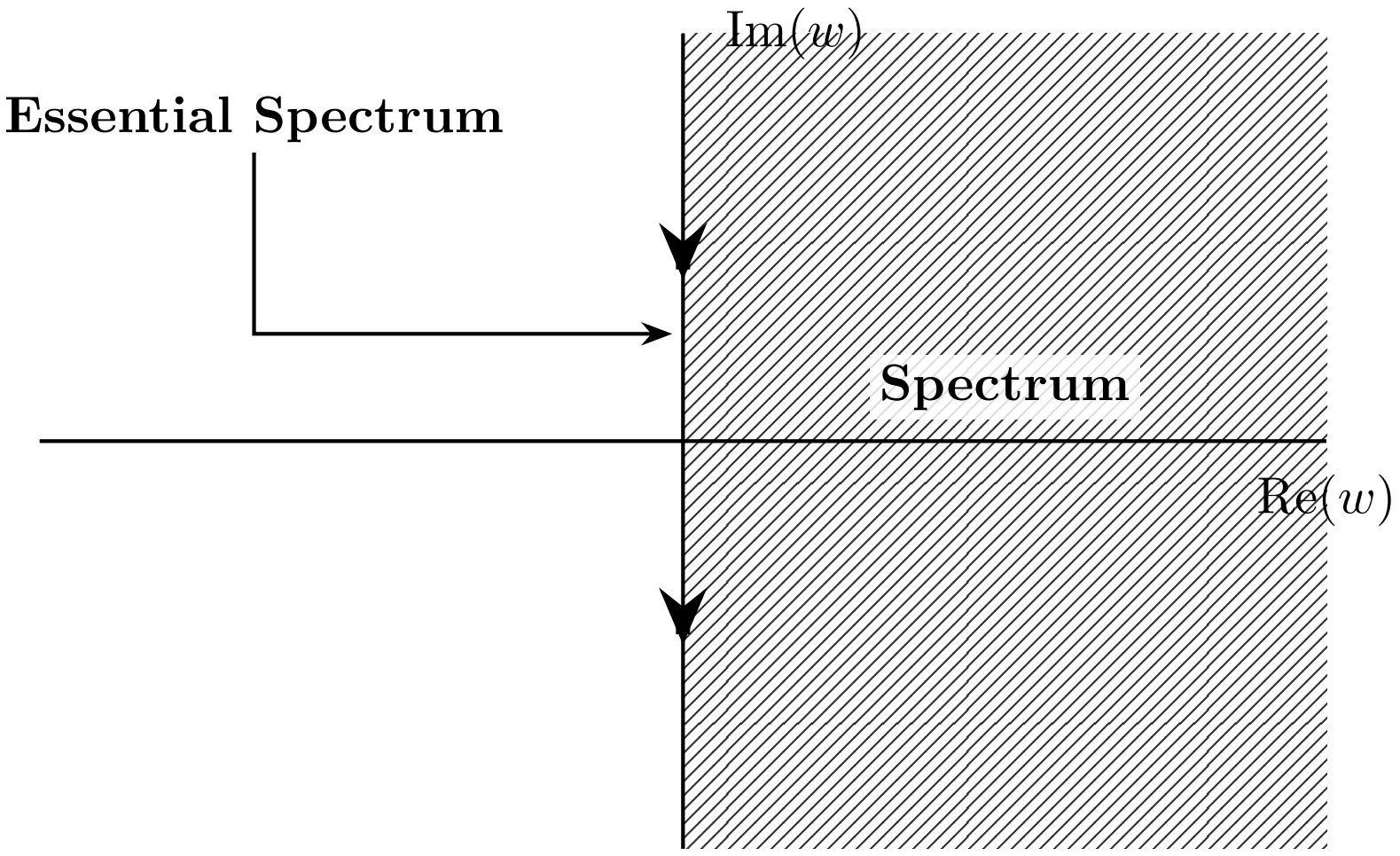

Next, we consider the differential operator $D$ on the domain $H_0^{1}$ specified in~\eqref{eqn: h_1_0}, which imposes a zero boundary condition at the origin.  By means of singular sequences (see~\citet[Theorem 7.3 of Chapter 9]{edmunds2018spectral}), its essential spectrum, in the Fredholm sense, is the imaginary axis, 
\begin{equation}
\label{eqn: ess-spectrum-d0}
\sigma_{\mathrm{ess}}(D; H^{1}_{0}) = \left\{ w =  i\xi \in \mathbb{C} \big |~ \mathrm{Im}(\xi) = 0 \right\} =  \left\{ w \in \mathbb{C} \big |~ \mathrm{Re}(w) = 0 \right\},
\end{equation}
whereas its spectrum is the closed right half-plane, 
\begin{equation}
\label{eqn: spectrum-d0}
\sigma(D; H^{1}_{0}) = \left\{ w =  i\xi \in \mathbb{C} \big |~ \mathrm{Im}(\xi) \leq 0 \right\} =  \left\{ w \in \mathbb{C} \big |~ \mathrm{Re}(w) \geq 0 \right\}.
\end{equation}
Both the spectral sets $\sigma_{\mathrm{ess}}(D, H_0^{1})$ and $\sigma(D, H_0^{1})$ are shown in~\Cref{fig: d0}.

A  comparison of~\Cref{fig: d0} with~\Cref{fig: d} shows that imposing the zero boundary condition changes the spectrum from the closed left half-plane to the closed right half-plane, while leaving the essential spectrum unchanged.  Thus, even for the simplest first-order operator, the choice of domain plays a decisive role in determining the spectrum. Moreover, these two realizations represent the two extremal cases, no boundary condition ($H^1$) and the full boundary condition ($H_0^1$), that are covered by the classical singular-sequence theory. To see the limitations of this framework when partial boundary conditions are present, we next turn to a second-order example.

%=========================================================%
\subsubsection{Spectrum of the advection-differential operator}
\label{subsubsec: cd-diff}

\begin{figure}[htb!]
    \centering
    \begin{tikzpicture}[scale=0.8]
        % 1. 坐标轴
        \draw[thick] (-9,0) -- (3,0) node[below=3pt] {\(\text{Re}(f(w))\)};
        \draw[thick] (0,-3) -- (0,3) node[right=5pt] {\(\text{Im}(f(w))\)};

        % 2. 填充抛物线开口内部（曲线左侧），限定在图的范围内
        % 关键修改：加上 variable=\y
        \fill[pattern=north east lines, pattern color=gray!70]
            plot[domain=-3:3, samples=150, smooth, variable=\y]
                ({ -\y*\y   }, {\y})
            -- (-9,3) -- (-9,-3) -- cycle;

        % 3. 抛物线 x = -y^2 + y
        % 关键修改：同样加上 variable=\y
        \draw[thick,  domain=-3:3, samples=150, smooth, variable=\y]
            plot ({ -\y*\y }, {\y});
            
        % 4. 添加标注
        \node[font=\bfseries, fill=white, fill opacity=0.85, text opacity=1, inner sep=2pt] (spec_txt) at (-6.0, 0.5) {Spectrum};
        \node[font=\bfseries, fill=white, fill opacity=0.85, text opacity=1, inner sep=2pt] (ess_txt) at (-3, 3) {Essential Spectrum};
       \draw[->, thick, >=Stealth] (ess_txt.south) to (-3, 1.8);            

    \end{tikzpicture}
    \caption{The essential spectrum and  spectrum of the advection-diffusion operator $A$ on $H^2 \cap H_0^1$ in the \(f(w)\)-plane. The parabola is the essential spectrum, and the hatched region is the spectrum, namely the closed region to the left of the parabola. }
    \label{fig: parabola}
\end{figure}
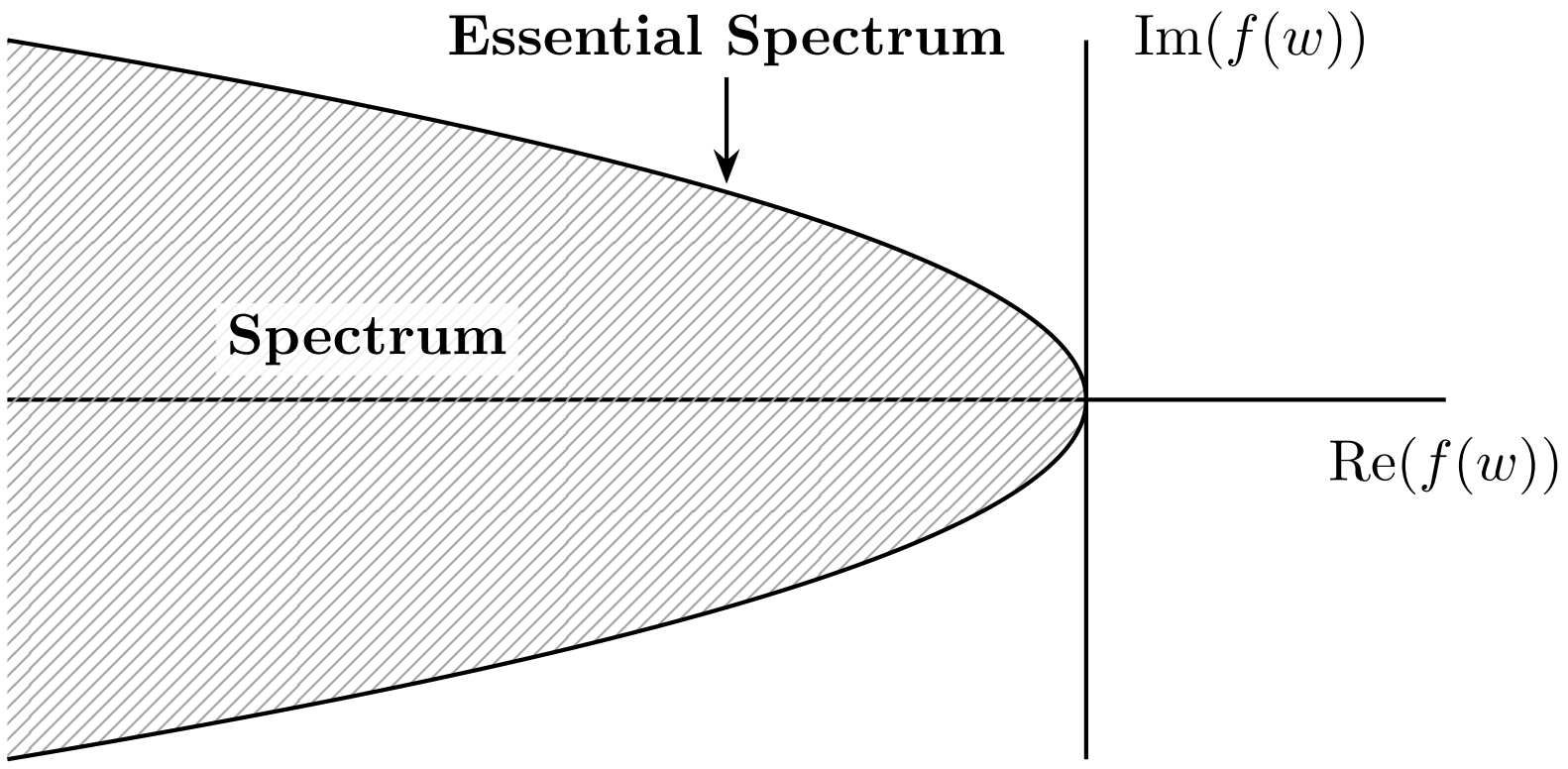

For the advection-diffusion operator $A$ specified in~\eqref{eqn: con-diff}, its symbol is 
\begin{equation}
\label{eqn: symbol-cd}
f(w) = w^2 + w.
\end{equation}
Evaluating the symbol along the imaginary axis $w = i\xi$ ($\xi \in \mathbb{R}$), which traces out the parabola $\mathrm{Re}(f(w)) = - (\mathrm{Im}(f(w)))^2$ in the $f(w)$-plane. According to the classical spectral theory in~\citet[Corollary 7.4 of Chapter 9]{edmunds2018spectral}, on the Sobolev space $H^{2}$ (without boundary conditions), its essential spectrum and spectrum are given by
\begin{equation}
\label{eqn: spectrum-no}
\sigma_{\mathrm{ess}}(A; H^2)= \left\{ f(w) \in \mathbb{C} \big |~\mathrm{Re}(w) = 0  \right\} \quad \mathrm{and} \quad  \sigma(A; H^2)= \left\{ f(w) \in \mathbb{C} \big |~\mathrm{Re}(w) \leq 0  \right\} .
\end{equation}
The essential spectrum $\sigma_{\mathrm{ess}}(A; H^2)$ is the parabola shown in~\Cref{fig: parabola}. However, since every complex number is attained by $f(w)$ at some $w$ with $\mathrm{Re}(w) \leq -1/2 < 0$,  the spectrum $\sigma(A; H^2)$ in~\eqref{eqn: spectrum-no} fills the entire complex plane $\mathbb{C}$. Similarly, by~\citet[Chapter 9, Theorem 7.3]{edmunds2018spectral}, on the Sobolev space $H^{2}_0$ (with full zero boundary conditions), the essential spectrum and spectrum are given by
\begin{equation}
\label{eqn: spectrum-full}
\sigma_{\mathrm{ess}}(A; H^2_0)= \left\{ f(w) \in \mathbb{C} \big |~\mathrm{Re}(w) = 0  \right\} \quad \mathrm{and} \quad   \sigma(A; H^2)= \left\{ f(w) \in \mathbb{C} \big |~\mathrm{Re}(w) \geq 0  \right\} .
\end{equation}
Geometrically,  the essential spectrum $\sigma_{\mathrm{ess}}(A, H_0^2)$ again coincides with the parabola itself, while $\sigma(A, H^2_0)$ in~\eqref{eqn: spectrum-full} is the closed region to the right of (exterior to) the parabola.

However, the classical approach above does not apply to the advection–diffusion operator~\eqref{eqn: con-diff} acting on the intermediate Sobolev space $H^2 \cap H_0^{1}$, which imposes only the single boundary condition $u(0) = 0$. Consequently,~\citet[Theorem 3]{reddy1994pseudospectra} instead determine its essential spectrum and  spectrum via the numerical range. The resulting spectrum coincides with neither\eqref{eqn: spectrum-no} nor~\eqref{eqn: spectrum-full}:  rather, it is the closed region to the left of (enclosed by) the parabola, while the essential spectrum remains the parabola itself, as illustrated in~\Cref{fig: parabola}. 

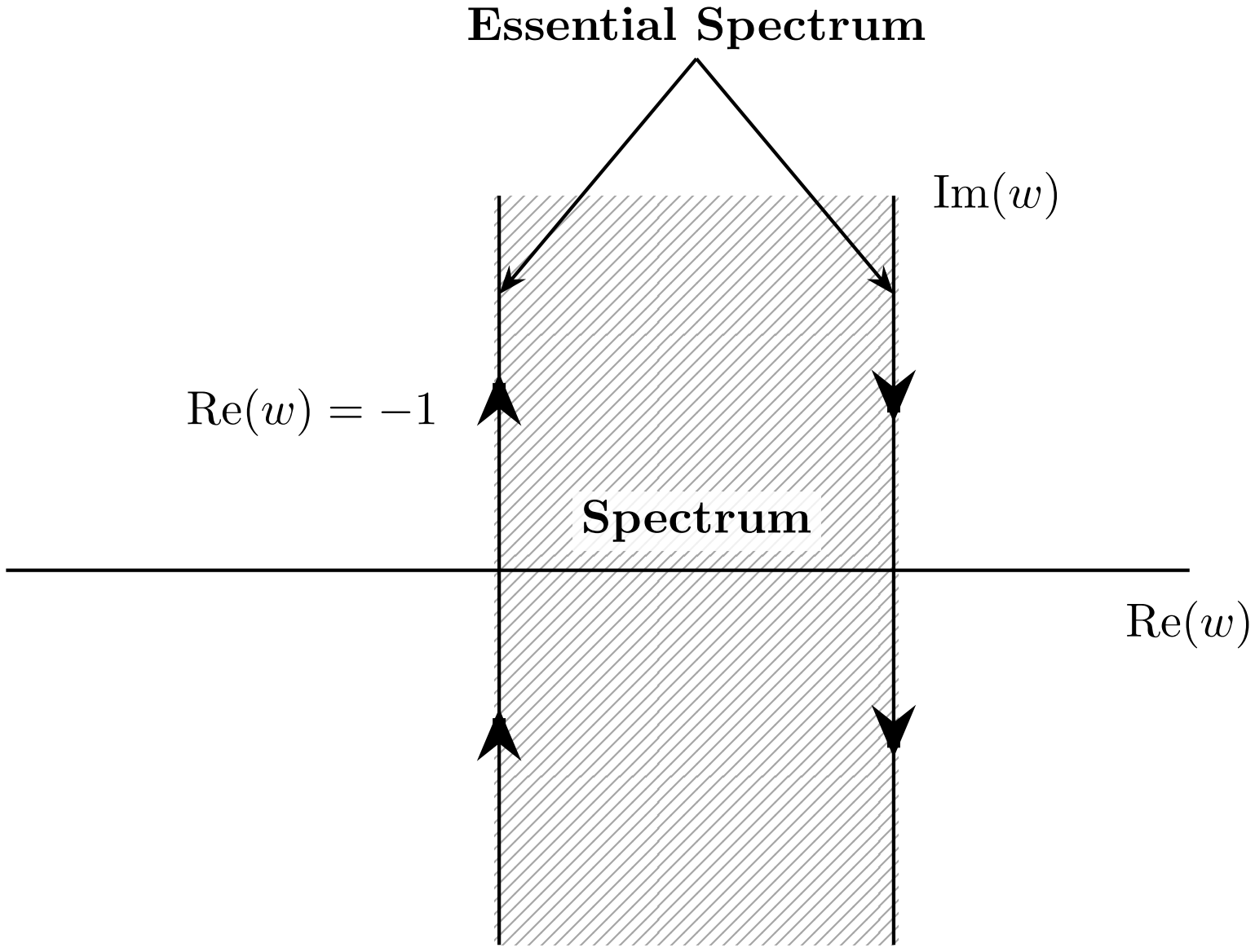
\begin{figure}[htb!]
    \centering
    \begin{tikzpicture}[scale=0.8]

        % 0. 在 x=-1 和 x=3 之间绘制阴影（放在最底层）
        % 稍微扩大一点边界(-1.05 和 3.05)防止线宽导致边缘留白
        \fill[pattern=north east lines, pattern color=gray!70] 
            (-1.05, -3.8) rectangle (3.05, 3.8);

        % 1. 绘制坐标轴 (无箭头)
        \draw[thick] (-6,0) -- (6,0) node[below=3pt] {\(\text{Re}(w)\)};
        \draw[thick] (3,-3.8) -- (3,3.8) node[right=5pt] {\(\text{Im}(w)\)};
        \draw[thick] (-1,-3.8) -- (-1,3.8) node[left=10pt, yshift=-50pt] {\( \text{Re}(w) = -1 \)};

        % 2. 只要箭头，不要长尾巴
        \draw[->, line width=3pt, >={Stealth[length=12pt, width=10pt]}] (3, 1.6) -- (3, 1.5);
        \draw[->, line width=3pt, >={Stealth[length=12pt, width=10pt]}] (3, -1.8) -- (3, -1.9);
        \draw[->, line width=3pt, >={Stealth[length=12pt, width=10pt]}] (-1, 1.9) -- (-1, 2.0);
        \draw[->, line width=3pt, >={Stealth[length=12pt, width=10pt]}] (-1, -1.5) -- (-1, -1.4);
        
        % 3. 添加标注
        \node[font=\bfseries, fill=white, fill opacity=0.85, text opacity=1, inner sep=2pt] (spec_txt) at (1.0, 0.5) {Spectrum};
        \node[font=\bfseries, fill=white, fill opacity=0.85, text opacity=1, inner sep=2pt] (ess_txt) at (1.0, 5.5) {Essential Spectrum};
        \draw[->, thick, >=Stealth] (ess_txt.south) to (-1, 2.8);        
        \draw[->, thick, >=Stealth] (ess_txt.south) to (3, 2.8);       

    \end{tikzpicture}
    \caption{The spectrum and essential spectrum of \(A\) on $H^2 \cap H^1_0$ in the \(w\)-plane. 
             The hatched region is the spectrum, namely the closed vertical strip between $\mathrm{Re}(w) = 0$ and $\mathrm{Re}(w) = -1$, 
             and the two vertical lines form the essential spectrum.}
    \label{fig: two-line}
\end{figure}

Furthermore, when pulled back from the $f(w)$-plane to the $w$-plane via the symbol~\eqref{eqn: symbol-cd}, the spectrum corresponds to the closed vertical strip between $\mathrm{Re}(w) = -1$ and $\mathrm{Re}(w) = 0$, while the essential spectrum corresponds to the two oppositely oriented vertical lines $\mathrm{Re}(w) = -1$ and $\mathrm{Re}(w) = 0$, as shown in~\Cref{fig: two-line}. 

This second-order example starkly highlights the gap in existing spectral theory: the classical singular-sequence approach characterizes only the extremal realizations on $H^2$ and $H^2_0$, whereas the numerical-range method handles the partial-boundary-condition realization on $H^2 \cap H_0^1$ but neither encompasses $H^2$ and $H^2_0$ nor extends systematically to higher-order operators. Thus, even for a single constant-coefficient differential expression on $\mathbb{R}_+$, a unified framework that treats all boundary conditions on an equal footing is still lacking.
%\begin{figure}[htb!]
%
%	\begin{subfigure}[b]{0.3\textwidth}
%		\centering
%		\    \includegraphics[width=\linewidth,height=4.5cm]{figures/unitcircle.pdf}
%			\caption{ \(\ a(t)=t^{-1}\)}
%		\label{fig:unitcircle}
%	\end{subfigure}
%	\hfill
%	\begin{subfigure}[b]{0.3\textwidth}
%		\centering
%		\includegraphics[width=\linewidth,height=4.5cm]{figures/three-leaf.pdf}
%		\caption{ \(a(t)=t+t^{-2}\)}
%		\label{fig:threeleaf}
%	\end{subfigure}
%	\hfill
%	\begin{subfigure}[b]{0.3\textwidth}
%		\centering
%		\includegraphics[width=\linewidth,height=4.5cm]{figures/f_ellipse.pdf}
%		\caption{\(\ a(t)=t+(2t)^{-1}\)}
%		\label{fig:ellipse}
%	\end{subfigure}
%	\caption{essential spectrum of Toeplitz operator \(T(a)\)}
%\end{figure}
% \citet{trefethen2005spectra} defined the symbol of the operator and obtained the spectrum in terms of the symbol function, but they did not consider the essential spectrum. \citet{bottcher2005spectral} proved that the essential spectrum of a Toeplitz operator is the range of its symbol on the unit circle. Noting that the essential spectrum of the convection-diffusion operator is the range of its symbol, as defined in \citep{trefethen2005spectra}, on the real axis, we seek to extend the definition and spectral properties of the classical Toeplitz operators in \citep{bottcher2005spectral}. Our aim is to include the convection-diffusion operator within this extended framework.

%%%%%%%%%%%%%%%%%%%%%%%%%%%%%%%%%%%%%%%%
\subsection{Key ideas: Matrix representation and banded Toeplitz operators}
\label{subsec: key}

The key idea originates from the fact that $L^2$, as a separable Hilbert space, admits an orthogonal decomposition. Specifically, the functions based on the Laguerre polynomials, given by
\begin{equation}
\label{eqn: basis}
\psi_n(x)=e^{-\frac{x}{2}} \varphi_n(x), \quad n = 0, 1, 2, \ldots,
\end{equation}
form such a basis, where $\varphi_n(x)$ is the $n$-th Laguerre polynomial. Their orthonormality follows from that of the Laguerre polynomials with respect to the weight $e^{-x}$ on $\mathbb{R}_+$, and their completeness from the density of polynomials in the corresponding weighted $L^2$ space. The Laguerre polynomials are given by Rodrigues' formula and admit the explicit expansion
\[
\varphi_n(x)=\frac{e^x}{n!}\frac{d^n}{dx^n}(e^{-x}x^n)=\sum_{k=0}^n \binom{n}{k}\frac{(-1)^k}{k!}x^k,
\]
which can be found in~\citet{jackson1941fourier}. Their generating function is
\[
\sum_{n=0}^{\infty} \varphi_n(x) t^{n} = \frac{1}{1-t} e^{- \frac{xt}{1-t}}, \quad |t| < 1.
\]
Differentiating this identity with respect to $x$, expanding $t/(1-t) = \sum_{n=1}^{\infty} t^n$, and comparing the coefficients of $t^n$, we obtain $D\varphi_n = - \sum_{k=0}^{n-1} \varphi_k$, which, together with~\eqref{eqn: basis}, yields
\begin{equation}
\label{eqn: diff-basis}
D\psi_n=-\frac{1}{2}\psi_n-\sum_{k=0}^{n-1}\psi_k, \qquad n=0, 1, 2, \ldots.
\end{equation}
Thus, the first-order differential operator $D$ maps each basis function to a finite linear combination of itself and the preceding basis functions. Collecting these identities yields the infinite matrix representation
\begin{equation}
\label{eqn: diff-basis-rep}
D\left(\psi_0, \psi_1, \psi_2, \ldots \right) = \left(\psi_0, \psi_1, \psi_2, \ldots \right) \begin{pmatrix}
-\frac{1}{2} & -1 & -1 & \cdots\\[2mm]
0 & -\frac{1}{2} & -1 & \cdots\\[2mm]
0 & 0 & -\frac{1}{2} & \cdots\\[2mm]
\vdots & \vdots & \vdots & \ddots
\end{pmatrix}. 
\end{equation}
With rows and columns indexed from zero, the $n$-th column contains the coefficients of $D\psi_n$. For convenience, we denote this matrix by $\hat{D}$. Let $J$ be the left-shift  operator with $1$ on the superdiagonal, given by
\[
J=
\begin{pmatrix}
0   &1  &0    &\cdots   \\
0   &0   &1   &\cdots   \\
0   &0   &0    &\cdots   \\
\vdots &\vdots &\vdots &\ddots
\end{pmatrix}.
\]
We can then rewrite $\hat{D}$ in terms of $J$ as
\begin{equation}
\label{eqn: d-hat}
\hat{D} = - \frac{1}{2} I - \sum_{k=1}^{\infty} J^{k}.
\end{equation}
Hence, $\hat{D}$ has a Toeplitz structure, although it does not define a bounded operator.

\begin{figure}[htb!]
	\centering
	\begin{subfigure}[t]{0.44\linewidth}
		\centering
		\begin{tikzpicture}[scale=0.5]
			% Exterior |z| > 1 and interior |z| < 1
			\fill[pattern=crosshatch, pattern color=black!60, even odd rule]
				(-6,-3.8) rectangle (6,3.8)
				(0,0) circle (2);
			\fill[pattern=dots, pattern color=black!60]
				(0,0) circle (2);

			% Coordinate axes
			\draw[thick] (-6,0) -- (6,0)
				node[below left=0pt, xshift = 10pt, fill=white, fill opacity=0.85, text opacity=1, inner sep=1.5pt] {\small $\operatorname{Re}(z)$};
			\draw[thick] (0,-3.8) -- (0,3.8)
				node[below right=3pt, fill=white, fill opacity=0.85, text opacity=1, inner sep=1.5pt] {\small $\operatorname{Im}(z)$};

			% Unit circle |z| = 1 (counterclockwise orientation)
			\draw[line width=1.5pt] (0,0) circle (2);
			\draw[->, line width=1.5pt, >={Stealth[length=9pt, width=7pt]}]
				(78:2) arc (78:102:2);
			\draw[->, line width=1.5pt, >={Stealth[length=9pt, width=7pt]}]
				(258:2) arc (258:282:2);

			% Labels and punctured point z = 1
			\node[fill=white, fill opacity=0.85, text opacity=1, inner sep=2pt]
				(unit_circ) at (-3.0,-1.8) {\small $|z| = 1$};

			\fill[white] (2,0) circle (0.1);
			\draw[thick] (2,0) circle (0.1);
			\node[fill=white, fill opacity=0.85, text opacity=1, inner sep=2pt]
				(z_one) at (3.1,-0.7) {\small $z = 1$};
		\end{tikzpicture}
		\caption{$z$-plane}
		\label{subfig: circle}
	\end{subfigure}
	%\hfill
	\begin{subfigure}[t]{0.44\linewidth}
		\centering
		\begin{tikzpicture}[scale=0.5]
			% Left and right half-planes
			\fill[pattern=crosshatch, pattern color=black!60] (-6,-3.8) rectangle (0,3.8);
			\fill[pattern=dots, pattern color=black!60] (0,-3.8) rectangle (6,3.8);

			% Coordinate axes (imaginary axis highlighted to match |z| = 1)
			\draw[thick] (-6,0) -- (6,0)
				node[below left=0pt, xshift = 10pt, fill=white, fill opacity=0.85, text opacity=1, inner sep=1.5pt] {\small $\operatorname{Re}(w)$};
			\draw[line width=1.5pt] (0,-3.8) -- (0,3.8)
				node[below right=3pt, fill=white, fill opacity=0.85, text opacity=1, inner sep=1.5pt] {\small $\operatorname{Im}(w)$};

			% Downward orientation on the imaginary axis
			\draw[->, line width=1.5pt, >={Stealth[length=9pt, width=7pt]}] (0,2.0) -- (0,1.2);
			\draw[->, line width=1.5pt, >={Stealth[length=9pt, width=7pt]}] (0,-1.4) -- (0,-2.2);
		\end{tikzpicture}
		\caption{$w$-plane}
		\label{subfig: half}
	\end{subfigure}
	\caption{The linear fractional transformation~\eqref{eqn: linear-fractional} maps the $z$-plane to the $w$-plane.}
	\label{fig: lin-frac}
\end{figure}
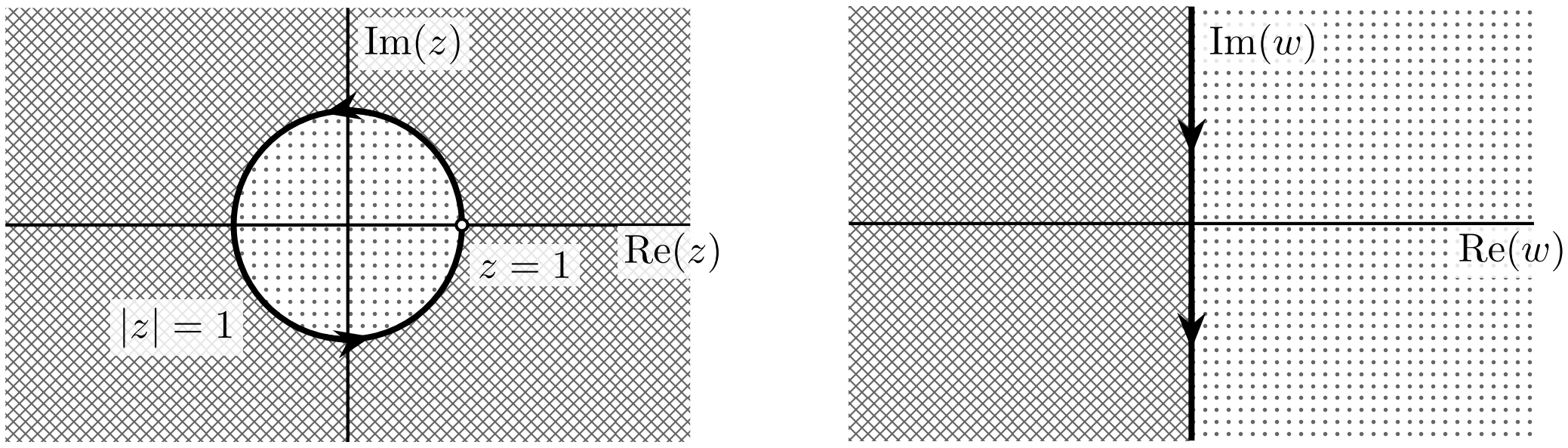

For any $f \in L^2$, expanding $f$ in the basis~\eqref{eqn: basis} gives
\begin{equation}
\label{eqn: f-orthogonal}
f = \sum_{k=0}^{\infty} f_k \psi_k.
\end{equation}
We define the coefficient sequence of $f$ as $\hat{f} = (f_0, f_1, f_2, \ldots)^{\top}$. Let $\mathbb{N}=\{ n \in \mathbb{Z} | n \geq 0 \}$ be the set of nonnegative integers. Clearly,  $\hat{f} \in\ell^{2}(\mathbb{N})$; for convenience,  we omit $\mathbb{N}$ and simply write $\ell^2$ in what follows.  The expansion~\eqref{eqn: f-orthogonal} can then be rewritten as
\begin{equation}
\label{eqn: f-vector}
f = \left(\psi_0, \psi_1, \psi_2, \ldots \right) \hat{f}. 
\end{equation}
Combining~\eqref{eqn: diff-basis-rep} and~\eqref{eqn: f-vector}, we obtain
\[
(\lambda I - D) f =  \left(\psi_0, \psi_1, \psi_2, \ldots \right) ( \lambda I - \hat{D} )\hat{f}.
\]
Furthermore, applying $D$ to $f$ requires $f \in H^1$. A formal, yet heuristic, observation is that
\[
-\frac12 I + \hat{D} = - (I - J)^{-1},
\]
which suggests that $\xi =  (J - I)^{-1}\hat{f} \in \ell^2$, that is, $\hat{f} = (J - I)\xi$ with $\xi \in \ell	^2$. The rigorous proof is given in~\Cref{sec: sobolev}. Hence, we are essentially led to consider the generalized operator
\[
( \lambda \hat{I} - \hat{D} )(J -I) = - \lambda (I - J) - \frac{1}{2} \left( I + J \right): \ell^2 \mapsto \ell^2. 
\]
From the theory of banded Toepltiz operator (see~\citet{bottcher2005spectral}), the symbol of the operator $- \lambda (I - J) - \left( I + J \right)/2$ is
\begin{equation}
\label{eqn: symbol-d}
a(z) = - \frac{1 + 2\lambda}{2} - \frac{1 - 2 \lambda }{2z}. 
\end{equation}
Note that $a(1) \equiv 1 \neq 0$ for all $\lambda \in \mathbb{C}$.  Solving $a(z) = 0$ for  $z \in \mathbb{T} \setminus \{1\}$, we obtain
\begin{equation}
\label{eqn: linear-fractional}
\lambda = w = \frac{1+ z}{2(1-z)},
\end{equation}
which, as a linear fractional transformation, maps the unit circle with the point $1$ removed onto the imaginary axis, as shown in~\Cref{fig: lin-frac}. Thus, the essential spectrum satisfies~\eqref{eqn: ess-spectrum-d}. 
Furthermore, since $z=0$ is a simple pole, $a(z)$ has a unique pole inside $|z|<1$. The winding number (see~\Cref{defn: wind-num} for the rigorous definition) then satisfies
\begin{equation}
\label{eqn: wind-num}
\mathrm{wind}(a) = N - P,
\end{equation}
where $N$ and $P$ denote the numbers of zeros and poles of the symbol $a$ inside $|z| < 1$, respectively. Since a point outside the essential spectrum belongs to the spectrum if and only if the winding number is nonzero, we need to determine when $a(z)$ has no zeros inside $|z| < 1$, that is, when its zero lies in $|z| > 1$. By~\eqref{eqn: linear-fractional}, this linear fractional transformation maps $|z|>1$ to $\mathrm{Re}(w)<0$, as shown in~\Cref{fig: lin-frac}. Thus, the spectrum satisfies~\eqref{eqn: spectrum-d}.

From the basis~\eqref{eqn: basis} and the expansion~\eqref{eqn: f-orthogonal}, the value of $f$ at the boundary $x = 0$ is given by
\[
f(0) =  \sum_{k=0}^{\infty} \hat{f}_k \psi_k(0) = \sum_{k=0}^{\infty} \hat{f}_k. 
\]
Thus, for any $f \in H^1_0$ satisfying the homogeneous boundary condition $f(0) = 0$,  we have
\begin{equation}
\label{eqn: f0}
\sum_{k=0}^{\infty} \hat{f}_k = 0.
\end{equation}
Similarly, a formal, yet heuristic, observation is that
\[
(I - J)^{-1} = \sum_{k=0}^{\infty} J^{k}.
\]
Therefore, in accordance with~\eqref{eqn: f0}, the first component of the transformed sequence satisfies
\begin{equation}
\label{eqn: xi_0}
\xi_0 = \left[ - (I - J)^{-1}\hat{f} \right]_{0} = - \sum_{k=0}^{\infty} \hat{f}_k = 0.
\end{equation}
Compared with the case without a boundary condition, we here need to impose the additional condition $J^{\top} \eta =\xi= (I - J)^{-1} \hat{f} $ for some $ \eta \in \ell^2$, that is, $\hat{f} = (J^{\top} - I) \eta$ with $\eta\in \ell^2$. The rigorous proof is shown in~\Cref{sec: dual}. Hence, we are essentially led to consider the generalized operator
\[
( \lambda \hat{I} - \hat{D} )(I - J^{\top} ) = - \lambda (J^{\top} - I) - \frac{1}{2} \left( J^{\top} + I \right): \ell^2 \mapsto \ell^2. 
\]
In the same way, we find that its symbol is
\begin{equation}
\label{eqn: symbol-d0}
a(z) =  - \frac{1 - 2\lambda}{2} - \frac{1 + 2 \lambda }{2} \cdot z.
\end{equation}
Solving $a(z) = 0$ on the punctured unit circle again yields the same linear fractional transformation~\eqref{eqn: linear-fractional} the imaginary axis, which maps the punctured unit circle onto the imaginary axis and shows that the essential spectrum satisfies~\eqref{eqn: ess-spectrum-d0}.  Furthermore, from the symbol in~\eqref{eqn: symbol-d0}, we see that $a(z)$ has no poles in $|z| < 1$.   Since a point outside the essential spectrum belongs to the spectrum if and only if the winding number is nonzero, we need to determine when $a(z)$ has a zero inside $|z| < 1$. This zero also satisfies~\eqref{eqn: linear-fractional},  which, as a linear fractional transformation, maps $|z|<1$ to $\mathrm{Re}(w)>0$, as shown in~\Cref{fig: lin-frac}. Thus, the spectrum satisfies~\eqref{eqn: spectrum-d0}.

\subsection{Overview of our main contributions}
\label{subsec: overview}

Building on the intuition presented in~\Cref{subsec: key}, we establish a unified theoretical framework, based on matrix representations and the spectral theory of banded Toeplitz operators, for characterizing the spectra and essential spectra of constant-coefficient differential operators
\begin{equation}
\label{eqn: differential-operator}
L = \sum_{k=0}^{n} a_k D^{k}, \qquad \mathrm{with}\quad  a_n \neq 0
\end{equation}
on the half-line across different classes of boundary conditions. Our main contributions are as follows.

\begin{itemize}
\item[(1)]  We first derive a matrix representation of the differential operator with respect to an orthogonal basis constructed from Laguerre polynomials, and establish the equivalence between the Sobolev space without boundary conditions and its sequence-space counterpart. We then derive a generalized resolvent and, by invoking the spectral theory of banded Toeplitz operators, characterize both the essential spectrum and the spectrum of the differential operator in the absence of boundary conditions.

\item[(2)] We extend our matrix-representation framework to differential operators on Sobolev spaces with fully homogeneous boundary conditions at the origin. In this representation, the boundary conditions translate into the vanishing of the first $n$ components of the corresponding coefficient sequence. As a consequence, the pole of order $n$ at $z=0$ that arise in the absence of boundary conditions are eliminated.

\item[(3)] We further extend the framework to differential operators on Sobolev spaces with partially homogeneous boundary conditions, as well as on their dual spaces, by combining basic results from functional analysis with the spectral theory of banded Toeplitz operators. The key challenge here is to characterize the bijectivity of the generalized operator, which we resolve by exploiting the coprimality of two polynomials. Finally, we apply the resulting theory to determine both the essential spectrum and the spectrum of the advection-diffusion operator under Dirichlet and Neumann boundary conditions.
\end{itemize}

\subsection{Organization of the paper}
\label{subsec: organization}

In~\Cref{sec:pre}, we review the necessary preliminaries on Sobolev spaces, functional analysis, and the spectral theory of Toeplitz operators for the subsequent spectral analysis of constant-coefficient differential operators on the half-line. In~\Cref{sec: sobolev}, we characterize both the essential spectrum and the spectrum of these operators on Sobolev spaces without boundary conditions at the origin, by means of our matrix-representation framework and the spectral theory of Toeplitz operators. In~\Cref{sec: dual}, we extend this framework to operators on Sobolev spaces with fully homogeneous boundary conditions at the origin. In~\Cref{sec: mixed}, we further demonstrate the versatility of our framework by extending it to operators on Sobolev spaces with partially homogeneous boundary conditions and on their dual spaces, and we illustrate its application to the advection-diffusion operator. Finally, in~\Cref{sec: conclu}, we summarize our findings and outline several directions for future research.

\section{Preliminaries}
\label{sec:pre}

In this section, we collect the definitions and preliminary results needed for the subsequent analysis. We begin by introducing Sobolev spaces on $\mathbb{R}_+$ and their equivalent sequence-space characterizations, then review some basic concepts of classical functional analysis, and finally present the spectral theory of Toeplitz operators, following the work of~\citet{bottcher2005spectral}.

\paragraph{Sobolev spaces}  Since $L^{2}$ and $\ell^2$ are isomorphic, we use $\| \cdot \|$ to denote the standard norm on both spaces, unless otherwise specified. Let $D$ denote the weak derivative; that is, $Df$  is the locally integrable function, if it exists, satisfying
\begin{equation}
\label{eqn: weak-deriv}
\int_{0}^{\infty} Df\cdot \phi dx = - \int_{0}^{\infty} f \cdot D\phi dx,
\end{equation}
for any $\phi \in C_c^{\infty}$, the space of smooth functions with compact support in $\mathbb{R}_+$.  We now give the precise definitions of the Sobolev spaces.
\begin{defn}[Sobolev spaces]
\label[definition]{defn: sobolev}
 For any integer $n \geq 1$, the Sobolev space $H^n$ is defined by
\begin{equation}
\label{eqn: hn-f}
H^{n} = \bigl\{ f \in L^{2} \bigm|   D  ^k f \in L^2, \; 1 \leq k \leq n \bigr\},
\end{equation}
equipped with the norm
\begin{equation}
\label{eqn: hn-f-norm}
\| f \|_{H^n} = \sum_{0 \leq k \leq n}  \| D^{k}f  \| < \infty.
\end{equation}
The subspace satisfying homogeneous boundary conditions at the origin is
\begin{equation}
\label{eqn: hn-0-f}
H_{0}^{n} = \bigl\{ f \in H^{n} \bigm| D^{k}f(0) = 0, \; 0 \leq k \leq n-1 \bigr\}.
\end{equation}
For any integer $0 < m < n$, the intermediate space is
\begin{equation}
\label{eqn: hn-mix-f}
H^{n} \cap H_{0}^{m} = \bigl\{ f \in H^{n} \bigm| D^{k}f(0) = 0, \; 0 \leq k \leq m-1 \bigr\}.
\end{equation}
\end{defn}
Since $J - I$ is injective on $\ell^{2}$, the corresponding sequence-space counterparts of the Sobolev spaces can be defined as follows.
\begin{defn}[Sequence-space Sobolev spaces]
\label[definition]{defn: sobolev-equiv}
 For any integer $n \geq 1$, the space $\mathcal{H}^n$ is defined by
\begin{equation}
\label{eqn: hn-f-vector}
\mathcal{H}^{n} = \left\{  \hat{f} \in \ell^2 \big |~ (J - I)^{-n} \hat{f} \in \ell^2 \right\},
\end{equation}
equipped with the norm
\begin{equation}
\label{eqn: hn-f-vector-norm}
\|\hat{f}\|_{\mathcal{H}^{n} } = \| (J - I)^{-n} \hat{f} \|.
\end{equation}
The subspace $\mathcal{H}_{0}^n$ is defined by
\begin{equation}
\label{eqn: hn-0-f-vector}
\mathcal{H}_{0}^{n} = \left\{  \hat{f} \in \mathcal{H}^n \big |~ (J - I)^{-n} \hat{f} = (J^{\top})^{n} \xi, \; \forall \xi \in \ell^2 \right\}.
\end{equation}
For any integer $0 < m < n$, the intermediate space is
\begin{equation}
\label{eqn: hn-mix-f-vector}
\mathcal{H}^{n} \cap \mathcal{H}_{0}^{m}  = \left\{  \hat{f}  \in \mathcal{H}^n  \big |~ (J - I)^{-m} \hat{f} = (J^{\top})^{m}  \xi, \; \forall \xi \in \mathcal{H}^{n-m} \right\}.
\end{equation}
\end{defn}
The equivalence between the Sobolev space in~\eqref{eqn: hn-f} and its sequence-space counterpart in~\eqref{eqn: hn-f-vector} is established in~\Cref{sec: sobolev}; the equivalence between~\eqref{eqn: hn-0-f} and~\eqref{eqn: hn-0-f-vector} is proved in~\Cref{sec: dual}; and the equivalence between~\eqref{eqn: hn-mix-f}  and~\eqref{eqn: hn-mix-f-vector} are shown in~\Cref{sec: mixed}.

\paragraph{Basic results from functional analysis.} By H\"older's inequality, one can readily verify that the differential operator $D$ is a closed operator. Since the proof is straightforward, we omit it and simply state the result as follows.
\begin{lemma}[Example 5.14 of Chapter 3 in~\citet{kato1976perturbation}]
\label{lem: weak-deriv-closed}
For any integer $n \geq 1$, the weak derivative $D$ is a closed operator on $H^{n-1}$, that is, if $u_k \in H^{n}$, and $u_k \rightarrow u$, and $Du_k \rightarrow v$ in $H^{n-1}$, then $u \in H^{n}$ and $Du = v$. 
\end{lemma}

Next, we recall the bounded inverse theorem, which is a direct corollary of the open mapping principle.
\begin{lemma}[Theorem of Chapter 15 in~\citet{lax2002functional}]
\label[lemma]{lem: bound-inverse}
Let $X$ and $Y$ be Banach spaces, and $T: X \mapsto Y$ be a bounded linear map that carries $X$ one-to-one onto $Y$. Then the inverse of $T$ is a bounded linear map of $Y \rightarrow X$. 
\end{lemma}

Furthermore, we recall the notion of Fredholm operators, which is central to characterizing the essential spectrum; following Atkinson's theorem, we formulate it in terms of invertibility modulo compact operators.
\begin{defn}[Chapter 27 in~\citet{lax2002functional}]
\label[definition]{defn: fredholm}
Let $X$ and $Y$ be Banach spaces. A bounded linear operator $T : X \mapsto Y$  is said to be Fredholm if it is invertible modulo compact operators, that is, if there exists a bounded linear operator $S: Y \mapsto X$ such that both $ST - I$ and $TS - I$ are compact, where $I$ denotes the identity operator on $X$ and on $Y$, respectively.
\end{defn}

Finally, since the differential operator is closed,~\citet[Theorem 6.7 of Chapter III]{kato1976perturbation}, implies that its spectrum is closed. Moreover, by the stability of the Fredholm index under small perturbations~\citep[Theorem 5.22 of Chapter IV]{kato1976perturbation}, its essential spectrum is also closed.  We summarize these facts in the following lemma.

\begin{lemma}
\label[lemma]{lem: close-spectrum}
Let the differential operator $L$ defined in~\eqref{eqn: differential-operator}. Then both its spectrum $\sigma(L)$ and its essential spectrum $\sigma_{\mathrm{ess}}(L)$ are closed subsets on the complex plane. 
\end{lemma}

\paragraph{Spectral theory of Toeplitz operators}  Finally, we recall some basic facts about Toeplitz operators from~\citet{bottcher2005spectral}. For a doubly infinite sequence $a = (\ldots, a_{-1}, a_{0}, a_{1}, \ldots)^{\top}$, the associated Toeplitz operator has the matrix representation
\begin{equation}
\label{eqn: toeplitz}
T(a)=\begin{pmatrix}
    a_0 & a_{-1} & a_{-2} & \cdots\\
    a_1 & a_0 & a_{-1} & \cdots\\
    a_2 & a_1 & a_0 & \cdots\\
    \vdots & \vdots & \vdots & \ddots
\end{pmatrix},
\end{equation}
and its symbol is the Fourier series
\begin{equation}
\label{eqn: foruier-series}
a(z) = \sum_{n=-\infty}^{\infty} a_n z^{n}, \qquad z \in \mathbb{T}. 
\end{equation}
Let $\mathbb{T} := \{z \in \mathbb{C} |~|z| = 1 \}$ be the unit circle in the complex plane. We define the Wiener algebra as follows. 
\begin{defn}[Wiener algebra]
\label{defn: wiener-alg}
The \emph{Wiener algebra} $W$ consists of all functions $a \in C(\mathbb{T})$ whose Fourier coefficients are absolutely convergent summable, equipped with the norm 
\begin{equation}
\label{eqn: wiener-alg}
\| a \|_{W} := \sum_{n=-\infty}^{\infty} |a_n| < \infty.
\end{equation}
\end{defn}

To describe how Toeplitz operators behave under symbol multiplication, we introduce the reflect symbol 
\begin{equation}
\label{eqn: foruier-series-conjugate}
\tilde{a}(z) = a(z^{-1})= \sum_{n=-\infty}^{\infty} a_n z^{-n},
\end{equation}
and the associated Hankel operator $H(a)$, whose matrix representation is 
\begin{equation}
\label{eqn: hankel}
H(a)=\begin{pmatrix}
    a_1 & a_2 & a_3 & \cdots\\
    a_2 & a_3 & a_4 & \cdots\\
    a_3 & a_4 & a_5 & \cdots\\
    \vdots & \vdots & \vdots & \ddots
\end{pmatrix}.
\end{equation}
For any $a \in W$, both $T(a)$ and $H(a)$ define bounded operators on $\ell^p$, $1\leq p \leq \infty$, where sequences are indexed by the nonnegative integers. The Toeplitz operator generated by the product of two symbols is given by the following identity.
\begin{lemma}[Proposition 1.3 in~\citet{bottcher2005spectral}]
\label[lemma]{lem: toeplitz-prod}
If $a, b \in W$, then
\begin{equation}
\label{eqn: top-prod}
T(ab) = T(a)T(b) + H(a)H(\tilde{b}).
\end{equation} 
\end{lemma}

To state the Fredholm and invertibility criteria for Toeplitz operators, we introduce the winding number of a nonvanishing symbol. 
\begin{defn}[Winding number]
\label[definition]{defn: wind-num}
Let $a \in W$ satisfy $a(z) \neq 0$ for any $z \in \mathbb{T}$.  The \emph{winding number} of the symbol $a$ about the origin is defined as
\begin{equation}
\label{eqn: wind-num}
\mathrm{wind}(a) = \frac{1  }{2\pi} \mathrm{arg}  [a(e^{i\theta})] \bigg |_{0}^{2\pi} = \frac{\lim\limits_{\theta \rightarrow 2\pi^{-}} \mathrm{arg}[a(e^{i\theta})] - \lim\limits_{\theta \rightarrow 0^{+}} \mathrm{arg} [a(e^{i\theta})]  }{2\pi} ,
\end{equation}
where $\mathrm{arg}[a(e^{i\theta})]$  denotes any continuous branch of the argument. If, in addition, $a$ is continuously differentiable, then
\begin{equation}
\label{eqn: wind-num-cd}
\mathrm{wind}(a) = \frac{1}{2\pi i} \int_{|z| = 1} \frac{a'(z)}{a(z)} dz,
\end{equation}
where the circle is traversed counterclockwise.
\end{defn}

The following result characterizes the Fredholmness of a Toeplitz operator in terms of its symbol and relates its Fredholm index to the winding number.
\begin{lemma}[Theorem 1.9 in~\citet{bottcher2005spectral}]
\label[lemma]{lem: bottcher-1-9}
Let $a \in W$ and $1 \leq p \leq \infty$. The operator $T(a)$ is Fredholm on $\ell^p$ if and only if $a(z) \neq 0 $ for all $z \in \mathbb{T}$. In that case, $\mathrm{Ind}[T(a)] = - \mathrm{wind}(a)$. 
\end{lemma}

In particular, by the integral representation in~\eqref{eqn: wind-num-cd}, if the symbol $a$ extends to a meromorphic function on an open neighborhood of the closed unit disk and has neither zeros nor poles on $\mathbb{T}$. Cauchy's argument principle then gives
\begin{equation}
\label{eqn: wind-num-cd-1}
\mathrm{wind}(a) = \frac{1}{2\pi i} \int_{|z| = 1} \frac{a'(z)}{a(z)} dz = N - P,
\end{equation}
where $N$ and $P$ denote the numbers of zeros and poles of the symbol $a$ inside $|z| < 1$, respectively, both counted with multiplicity. We conclude with the corresponding invertibility criterion.

\begin{lemma}[Corollary 1.11 in~\citet{bottcher2005spectral}]
\label[lemma]{lem: bottcher-1-11}
Let $a \in W$ and $1 \leq p \leq \infty$. The operator $T(a)$ is invertible on $\ell^{p}$  if and only if $a(z) \neq 0 $ for all $z \in \mathbb{T}$ and $\mathrm{wind}(a) = 0$. 
\end{lemma}

\section{Spectral analysis without boundary conditions: $H^n$}
\label{sec: sobolev}

In this section, we establish the spectral characterization for the differential operator $L$ given in~\eqref{eqn: differential-operator} on $H^n$ via a new approach based on its matrix representation and the theory of banded Toeplitz operators. Define the symbol of $L$ as 
\begin{equation}
\label{eqn: symbol-L}
f(w) = \sum_{k=0}^{n} a_k w^k.
\end{equation}
Although the following result was previously obtained in~\citet[Corollary 7.4 of Chapter 9]{edmunds2018spectral}, by means of singular sequences, we state it here and provide an entirely different proof, which forms the first part of our unified framework.
\begin{theorem}
\label{thm: hn}
Let $L$ be the constant-coefficient differential operator given in~\eqref{eqn: differential-operator}, with domain the Sobolev space $H^{n}$. Then, its 
essential spectrum is 
\begin{equation}
\label{eqn: ess-spectrum-hn}
\sigma_{\mathrm{ess}}(L; H^n) = \left\{ f(w) \in \mathbb{C} \big |~ \mathrm{Re}(w) = 0 \right\},
\end{equation}
and the spectrum is
\begin{equation}
\label{eqn: spectrum-hn}
\sigma(L; H^n) = \left\{ f(w) \in \mathbb{C} \big |~ \mathrm{Re}(w) \leq 0 \right\}.
\end{equation}
\end{theorem}

The proof of~\Cref{thm: hn} is divided into three steps.  First, as the base case of an induction, we establish a bijection between $H^1$ and $\mathcal{H}^{1}$. Second, we extend this bijection to $H^{n}$ and $\mathcal{H}^n$ by induction on $n$ and establish the equivalence of norms, show that $H^{n}$ and $\mathcal{H}^n$ re isomorphic. Finally, starting from the definition of the resolvent $(\lambda I - L)^{-1}$, we reduce the problem to that of a banded Toeplitz operator and complete the proof by applying the spectral theory of Toeplitz operators recalled in~\Cref{sec:pre}. 

We begin by noting that the operator $-1/2 + D$ is injective on $L^2$, that is, $\mathrm{Ker}(-1/2 + D) = \{0\}$. Indeed, any solution of $D f = f/2 $ has the form $f = ce^{1/2 x}$ for some constant $c$;  since $f$ is square-integrable, it follows that $c \equiv 0$ and hence $f = 0$.  We now establish the first step.

\begin{lemma}
\label[lemma]{lem: iso-h1}
The Sobolev space $H^{1}$ is in one-to-one correspondence with its sequence-space counterpart $\mathcal{H}^{1}$. In particular, $f \in H^{n}$ if and only if there exists a unique $\xi \in \ell^{2}$ such that $\hat{f} = (J - I) \xi$.  Moreover, setting $g= \sum_{k=0}^{\infty} \xi_k \psi_k$, we have $(-1/2 + D)f = g$.  
\end{lemma}

\begin{proof}[Proof of~\Cref{lem: iso-h1}]  For any $\xi \in \ell^2$, setting $\hat{f} = (J - I) \xi \in \mathcal{H}^{1}$ defines a bijection between $\ell^2$ and $\mathcal{H}^{1}$.  Next, we define $g = \sum_{k=0}^{\infty} \xi_k \psi_k \in L^2$, which satisfies $\| g\| = \| \xi \|$ by the isometric isomorphism between $L^2$ and $\ell^2$. For each $N \in \mathbb{N}$,  let $P_N$ denote the projection operator defined by
\[
P_N(\xi)_k : = \left\{ \begin{aligned}
                                & \xi_k, && k \leq N,\\
                                & 0,      && k > N.
                                \end{aligned} \right.
\]
Setting $\xi^{(N)} = P_N(\xi) $, we define $g^{(N)} = \sum_{k=0}^{N} \xi_k \psi_k$.  Since $\xi^{(N)} \rightarrow \xi$ in $\ell^2$, it follows that $g^{(N)} \rightarrow g$ in $L^2$.  By the matrix representation~\eqref{eqn: diff-basis-rep},  the operator $-1/2 + D$ acts on each basis function according to $\left( - 1/2+ D \right) \psi_k  = - \sum_{i=0}^{k} \psi_i$ for any
 $k \in \mathbb{N}$. Adopting the convention $\psi_{-1} = 0$ and subtracting the identity for $k - 1$ from that for $k$, we obtain the telescoping relation 
\[
\left( - \frac{1}{2} + D \right) \left( \psi_k -\psi_{k-1} \right) = - \psi_k, 
\]
Now let  $f^{(N)} = - \sum _{k=0}^{N} (\xi_{k} - \xi_{k+1}) \psi_k$ be the function in $L^2$ whose coefficient sequence is $(J -I) \xi^{(N)}$.  Since $\xi \in \ell_2$, it follows that $f^{(N)} \in H^{1}$, and applying $-1/2 + D$ to $f^{(N)}$ yields
\[
\left( - \frac{1}{2} + D \right) f^{(N)} = - \left( - \frac{1}{2} + D \right)\sum _{k=0}^{N} (\xi_{k} - \xi_{k+1}) \psi_k = \sum_{k=0}^{N} \xi_k \psi_k = g^{(N)}.
\]
Since $J - I$ is bounded on $\ell^2$ and $\xi^{(N)} \rightarrow \xi$ in $\ell^2$, we have $(J -I)\xi^{(N)} \rightarrow (J -I)\xi = \hat{f}$ in $\ell^2$, and hence $f^{(N)} \rightarrow f$ in $L^2$. Combining this with $(-1/2 + D)f^{(N)} = g^{(N)} \rightarrow g$ in $L^2$, we conclude from the closedness of $D$ in~\Cref{lem: weak-deriv-closed} that $f \in H^1$ and $(-1/2 + D)f = g$, which demonstrate $(-1/2 + D)$ is surjective.  Since $\mathrm{Ker}(-1/2 + D) = \{0\}$, the operator $-1/2 + D$ is also injective and hence a bijection from $H^{1}$ to $L^2$; thus $\hat{f} \mapsto f$ defines a bijection between $\mathcal{H}^{1}$ and $H^{1}$, which completes the proof. 
\end{proof}

Next, we establish the isomorphism between $H^{n}$ and $\mathcal{H}^{n}$. 
\begin{lemma}
\label[lemma]{lem: iso-hn}
The Sobolev space $H^{n}$ is isomorphic to its sequence-space counterpart $\mathcal{H}^{n}$. In particular, $f \in H^{n}$ if and only if there exists a unique $\xi \in \ell^{2}$ such that $\hat{f} = (J - I)^{n} \xi$. Moreover, setting $g= \sum_{k=0}^{\infty} \xi_k \psi_k$, we have $(-1/2 + D)^nf = g$.
\end{lemma}

\begin{proof}[Proof of~\Cref{lem: iso-hn}]
The proof is divided into two steps. In the first step, we establish a bijection between $H^{n}$ and $\mathcal{H}^n$ by induction on $n$. In the second step, we prove the equivalence between the norms,~\eqref{eqn: hn-f-norm} and~\eqref{eqn: hn-f-vector-norm}. We begin with the first step.

The base case $n=1$ holds by~\Cref{lem: iso-h1}. Now let $n \geq 2$, and assume as the induction hypothesis that the Sobolev space $H^{n-1}$ is in one-to-one correspondence with its sequence-space counterpart $\mathcal{H}^{n-1}$. Given $\hat{f} \in \mathcal{H}^{n}$, we define $\xi = (J - I)^{-1} \hat{f}$, so $\xi \in \mathcal{H}^{n-1}$. By the induction hypothesis, the function $g = \sum_{k=0}^{\infty} \xi_k \psi_k \in H^{n-1}$, and the correspondence between $\xi$ and $g$ is bijective. Arguing as in the proof of~\Cref{lem: iso-h1},  we conclude that $f \in H^{n}$ with $(-1/2 + D) f = g$. Since $(-1/2 + D)$ is injective, it  forms a bijection between $H^{n}$ and $\mathcal{H}^{n}$.

Next, we show that the norms,~\eqref{eqn: hn-f-norm} and~\eqref{eqn: hn-f-vector-norm}, are equivalent. By~\eqref{eqn: diff-basis-rep} and the bound $\| I \pm J \| \leq 2$, we have
\[
\| D^{k} f \| = \| \hat{D}^{k} \hat{f} \| \leq \| \hat{D}^{k} (J - I)^{n} \| \cdot \| \hat{f} \|_{\mathcal{H}^{n}} \leq 2^{n-k} \| \hat{f} \|_{\mathcal{H}^{n}}.
\]
Summing over $k$, we obtain
\begin{equation}
\label{eqn: leq-norm}
\| f \|_{H^{n}} = \sum_{k=0}^{n} \| D^{k} f \| \leq  \left( \sum_{k=0}^{n} 2^{n-k}  \right)  \| \hat{f} \|_{\mathcal{H}^{n}} \leq 2^{n+1} \| \hat{f} \|_{\mathcal{H}^{n}}.
\end{equation}
For the reverse inequality, since $(-1/2 + D)^nf = g =  \sum_{k=0}^{\infty} \xi_k \psi_k$, we have 
\begin{equation}
\label{eqn: geq-norm}
\| \hat{f} \|_{\mathcal{H}^{n}} = \| (J - I)^{-n} \hat{f} \| = \left\| \left(- \frac{1}{2} + D \right)^{n} f\right\| \leq \sum_{k=0}^{n} \binom{n}{k} 2^{-(n-k)} \| D^{k} f \| \leq \left( \frac{3}{2} \right)^{n} \| f \|_{H^{n}}.
\end{equation}
Combing~\eqref{eqn: leq-norm} and~\eqref{eqn: geq-norm}, we obtain the norm equivalence
\begin{equation}
\label{eqn: equiv-norm}
\left( \frac{2}{3} \right)^{n} \| \hat{f} \|_{\mathcal{H}^{n}} \leq \| f \|_{H^{n}} \leq 2^{n+1} \| \hat{f} \|_{\mathcal{H}^{n}}.
\end{equation}
Thus, the proof is complete.
\end{proof}

Finally, we use the spectral theory of Toeplitz operator to complete the proof of~\Cref{thm: hn}
\begin{proof}[Proof of~\Cref{thm: hn}]
For the differential operator in~\eqref{eqn: differential-operator}, we consider its resolvent
\[
(\lambda I - L)^{-1} : L^2 \mapsto H^n.
\]
The boundedness of its resolvent is characterized by the norm identity 
\[
\| (\lambda I - L)^{-1} \|_{L^2 \mapsto H^{n}} = \| (\lambda I - \hat{L})^{-1} \|_{\ell^{2} \mapsto \mathcal{H}^{n}} =  \left\| \left[ (\lambda I - \hat{L}) (J - I)^{n} \right]^{-1} \right\|.
\]
Thus, $\lambda I - L$ is invertible from $H^n$ to $L^2$ if and only if $ (\lambda I - \hat{L}) (J - I)^{n}$ is invertible on $\ell^2$. Moreover, according to~\Cref{defn: fredholm}, the boundedness of a pseudo-inverse $S: L^2 \mapsto L^2$ satisfies 
\[
\| S \|_{L^2 \mapsto H^{n}} =   \left\| \left[ \hat{S} (J - I)^{n} \right]^{-1} \right\|. 
\]
Consequently, $\lambda I - L$ is Fredholm, that is, invertible module compact operators, if and only if $ (\lambda I - \hat{L}) (J - I)^{n}$ is Fredholm on $\ell^2$. 

Next, we consider the generalized operator $(\lambda I - \hat{L}) (J - I)^{n}$. First we expand it as
\begin{equation}
\label{eqn: hn-gen-resol}
(\lambda I - \hat{L}) (J - I)^{n} = \lambda (J - I)^{n} - \sum_{k=0}^{n} \frac{1}{2^k}(J+I)^{k}(J - I)^{n-k} 
\end{equation}
 which is clearly a banded Toeplitz operator; moreover, it is upper-triangular. From the expansion in~\eqref{eqn: hn-gen-resol}, we find that its symbol is
\begin{equation}
\label{eqn: hn-gen-resol-sym}
a(z) = \left[ \lambda (1 - z)^n - \sum_{k=0}^{n} \frac{a_k}{2^k}(1+z)^{k}(1 -z)^{n-k}  \right] \cdot \frac{1}{z^n}
\end{equation}
with $a(1) = - a_n \neq 0$. Applying the linear fractional transformation in~\eqref{eqn: linear-fractional} from $z$-plane to $w$-plane maps  the punctured unit circle $\mathbb{T} \setminus \{ 1 \}$ onto the imaginary axis. By~\Cref{lem: bottcher-1-9}, $a(z) = 0$ on the unit circle if and only if 
\[
\lambda = f(w) = \sum_{k=0}^{n} a_k w^k, \quad \mathrm{Re}(w) = 0, 
\]
which confirms the characterization of the essential spectrum in~\eqref{eqn: ess-spectrum-hn}.  Furthermore, from the expression for the symbol in~\eqref{eqn: hn-gen-resol}, we see that inside the unit disk  $|z| < 1$, $z=0$ is a pole of multiplicity $n$.  By~\eqref{lem: bottcher-1-11}, $\lambda \in \sigma(L) \setminus \sigma_{\mathrm{ess}}(L)$ if and only if the symbol has at least one zero outside the closed unit disk, that is, in $|z| > 1$, so that the winding number of $a(z)$ is nonzero, since the total number of zeros of the numerator is $n$. Similarly, transforming from the $z$-plane to the $w$-plane maps the exterior of the unit disk $|z| > 1$ onto the open left half-plane $\mathrm{Re}(w) < 0$. Writing the characteristic polynomial in the $w$-plane as
\[
\lambda - f(w) = - a_n \prod_{k=1}^{n} (w - w_k),
\]
we conclude that  $\lambda \in \sigma(L) \setminus \sigma_{\mathrm{ess}}(L)$  if and only if at least one root satisfies $\mathrm{Re}(w_k) < 0$. Combining with the essential spectrum in~\eqref{eqn: ess-spectrum-hn}, we confirms that the spectrum satisfies~\eqref{eqn: ess-spectrum-hn}.
\end{proof}

%\begin{lemma}
%\label{lem: equiv-hn}
%Let $\lambda \in \mathbb{C}$. The following two equivalences holds:
%\begin{itemize}
%\item[(1)] $\hat{L} - \lambda I$ is Fredholm if and only if $(\hat{L} - \lambda I) (I - J)^n$ is Fredholm.
%\item[(2)] $\hat{L} - \lambda I$ is invertible if and only if $(\hat{L} - \lambda I) (I - J)^n$ is invertible.
%\end{itemize}
%\end{lemma}

%\begin{proof}[Proof of~\Cref{thm: hn}]
%
%\end{proof}

%\paragraph{Step 5: Norm equivalence.}
%Let $f \in H^{n}$ and $\hat{f} = (I - J)^{n}\xi$. By~\eqref{eqn: dk-rep} and $\| I \pm J \| \leq 2$,
%\begin{equation*}
%\| D^{k} f \| \leq 2^{n-k} \| \xi \| \qquad \text{for } 0 \leq k \leq n,
%\end{equation*}
%and therefore
%\begin{equation*}
%\| f \|_{H^{n}} \leq 2^{n+1} \| \xi \| = 2^{n+1} \| \hat{f} \|_{\mathcal{H}^{n}}.
%\end{equation*}
%For the reverse inequality, expanding $\left( -\frac{1}{2} + D \right)^{n}$ by the binomial theorem and using~\eqref{eqn: dk-rep}, we find that $\left( -\frac{1}{2} + D \right)^{n} f$ has coefficient sequence
%\begin{equation*}
%\left( -\frac{1}{2} \right)^{n} \sum_{k=0}^{n} \binom{n}{k} (I + J)^{k} (I - J)^{n-k} \xi = \left( -\frac{1}{2} \right)^{n} (2I)^{n} \xi = (-1)^{n} \xi.
%\end{equation*}
%Consequently,
%\begin{equation*}
%\| \hat{f} \|_{\mathcal{H}^{n}} = \| \xi \| = \left\| \left( -\frac{1}{2} + D \right)^{n} f \right\| \end{equation*}
%Combining the two inequalities, we obtain

%%which completes the proof.

\section{Spectral analysis under full boundary conditions:  $H^n_{0}$}
\label{sec: dual}
Parallel to~\Cref{sec: sobolev}, we now turn to the differential operator $L$ given in~\eqref{eqn: differential-operator} on the domain $H_0^n$, which imposes full homogeneous boundary conditions at the origin. While the spectral characterization in this case was classically established in~\citet[Theorem 7.3 of Chapter 9]{edmunds2018spectral} using singular sequences, we here derive it here within the same matrix-representation and Toeplitz-operator framework developed in~\Cref{sec: sobolev}. Although~\citet{trefethen2005spectra} describe that theorem and the result of~\citet{reddy1993pseudospectra} as covering partial boundary conditions,  both results apply only to full homogeneous boundary conditions. Partial boundary conditions are treated separately in ~\Cref{sec: mixed}. The following theorem characterizes the essential spectrum and the spectrum of the differential operator $L$ on $H_0^n$.
\begin{theorem}
\label{thm: hn-0}
Let $L$ be the constant-coefficient differential operator defined in~\eqref{eqn: differential-operator}, with domain $H_0^{n}$ and symbol $f(w)$ given by~\eqref{eqn: symbol-L}. Then, its essential spectrum is
\begin{equation}
\label{eqn: ess-spectrum-hn-0}
\sigma_{\mathrm{ess}}(L; H_0^n) = \left\{ f(w) \in \mathbb{C} \big |~ \mathrm{Re}(w) = 0 \right\},
\end{equation}
and its spectrum is 
\begin{equation}
\label{eqn: spectrum-hn-0}
\sigma(L; H_0^n) = \left\{ f(w) \in \mathbb{C} \big |~ \mathrm{Re}(w) \geq 0 \right\}.
\end{equation}
\end{theorem}

Similarly to~\Cref{sec: sobolev}, we first establish that $H^{n}_0$ and $\mathcal{H}^{n}_0$ are isomorphic. We then reduce the problem to that of a banded Toeplitz operator and complete the proof by applying the spectral theory of Toeplitz operators recalled in~\Cref{sec:pre}. We begin with the first step. 

\begin{lemma}
\label[lemma]{lem: iso-hn-0}
The Sobolev space $H^{n}_0$ is isomorphic to its sequence-space counterpart $\mathcal{H}^{n}_0$. In particular, $f \in H^{n}_0$ if and only if there exists a unique $\xi \in \ell^{2}$ such that $\hat{f} = (I - J^{\top})^{n} \xi$.
\end{lemma}
\begin{proof}[Proof of~\Cref{lem: iso-hn-0}]
By~\Cref{lem: iso-hn}, we have already established that $H^{n}$ and $\mathcal{H}^{n}$ are isomorphic. We now consider the homogeneous boundary conditions, which state that
\[
f(0) = Df(0) = \cdots = D^{n-1} f(0) = 0,
\]
which are equivalent to 
\begin{equation}
\label{eqn: homo-bdy}
f(0) = \left( - \frac12 + D \right) f(0) = \cdots = \left( - \frac12 + D \right)^{n-1} f(0) = 0. 
\end{equation}
On the other hand, we observe that for any $\xi \in \ell^{2}$, its first component satisfies
\begin{equation}
\label{eqn: xi-0}
\xi_0 = - \sum_{k=0}^{\infty} [(J-I)\xi]_{k}.
\end{equation}
Thus, by~\eqref{eqn: xi-0}, the homogeneous boundary condition in~\eqref{eqn: homo-bdy} are equivalent to 
\begin{equation}
\label{eqn: homo-bdy-equiv}
[(J - I)^{n-1}\xi]_0 = [(J - I)^{n-2}\xi]_0 = \cdots = \xi_0 = 0, 
\end{equation}
which implies that for $1 \leq m \leq n$, 
\[
\sum_{k=0}^{m-1}\binom{m-1}{k}(-1)^{k} \xi_k = 0. 
\]
Consequently, the homogeneous boundary conditions are equivalent to $\xi_0 = \xi_1 = \cdots = \xi_{n-1} = 0$. It follows that $(J-I)^{-n}\hat{f}=\xi=(J^{\top})^{n} \eta$ for some $\eta \in \ell^2$ , and hence the proof is complete.
\end{proof}

We now use the spectral theory of Toeplitz operator to complete the proof of~\Cref{thm: hn-0}. 
\begin{proof}[Proof of~\Cref{thm: hn-0}]
 As in the analysis for $H^n$, $\lambda I - L$ is invertible or Fredholm from $H_0^{n}$ to $L^2$ if and only if the generalized operator $(\lambda I - \hat{L}) (I - J^{\top})^{n}$ is invertible or Fredholm on $\ell^2$. We therefore consider the generalized operator 
\begin{equation}
\label{eqn: hn-0-gen-resol}
(\lambda I - \hat{L}) (I - J^{\top})^{n} = \lambda (I - J^{\top})^{n} - \sum_{k=0}^{n} \frac{1}{2^k} (I + J^{\top})^{k} (I - J^{\top})^{n-k},
\end{equation}
which is clearly a banded Toeplitz operator; however, it is lower-triangular. Its symbol is
\begin{equation}
\label{eqn: hn-0-gen-resol-sym}
a(z) = \lambda (1-z)^{n} - \sum_{k=0}^{n} \frac{a_k}{2^k}(1+z)^{k}(1 -z)^{n-k} 
\end{equation}
with $a(1) = -a_n \neq 0$. Similarly, applying the linear fractional transformation in~\eqref{eqn: linear-fractional} from $z$-plane to $w$-plane maps  the punctured unit circle $\mathbb{T} \setminus \{ 1 \}$ onto the imaginary axis. By~\Cref{lem: bottcher-1-9}, $a(z) = 0$ on the unit circle if and only if 
\[
\lambda = f(w) = \sum_{k=0}^{n} a_k w^k, \quad \mathrm{Re}(w) = 0, 
\]
which gives the stated characterization of the essential spectrum in~\eqref{eqn: ess-spectrum-hn-0}.  Furthermore, the symbol in~\eqref{eqn: hn-gen-resol} has no poles inside the unit disk  $|z| < 1$. Away from the essential spectrum,~\eqref{lem: bottcher-1-11} therefore reduces to whether $a(z)$ has a zero inside  $|z| < 1$: such a zero makes its winding number nonzero. The linear fractional transformation in~\eqref{eqn: linear-fractional} maps $|z| < 1$ onto the open right half-plane $\mathrm{Re}(w) > 0$. Writing the characteristic polynomial in the $w$-plane as
\[
\lambda - f(w) = - a_n \prod_{k=1}^{n} (w - w_k),
\]
we conclude that  $\lambda \in \sigma(L) \setminus \sigma_{\mathrm{ess}}(L)$  if and only if at least one root satisfies $\mathrm{Re}(w_k) > 0$. Combining with the essential spectrum in~\eqref{eqn: ess-spectrum-hn-0}, we confirms that the asserted characterization of the full spectrum given in~\eqref{eqn: ess-spectrum-hn-0}.

\end{proof}

The approach developed in this section extends naturally to the following Sobolev space:
\begin{equation}
\label{eqn: dual-gen}
\widetilde{H}^{n}_{m, 0} =  \left\{ f \in H^{n} \bigg | \left(- \frac12 + D\right)^{k}f(0) = 0, \; m \leq k \leq n-1 \right\}.
\end{equation}
Repeating the proof of~\Cref{lem: iso-hn-0},  we see that this space is isomorphic to the sequence space:
\begin{equation}
\label{eqn: dual-gen-vect}
\widetilde{\mathcal{H}}^{n}_{m, 0} = \left\{  \hat{f}  \in \mathcal{H}^n  \big |~ (J - I)^{-(n-m)} \hat{f} = (J^{\top})^{n-m}  \xi, \; \forall \xi \in \mathcal{H}^{m}\right\}.
\end{equation}
Note that the Sobolev space~\eqref{eqn: dual-gen} differs from the dual space of the intermediate space $H^n \cap H_0^m$ given in~\eqref{eqn: hn-mix-f}, which is defined by
\begin{equation}
\label{eqn: hn-mix-f-dual}
\left( H^{n} \cap H^{m}_{ 0} \right)^{*} =  \left\{ f \in H^{n} \big | D^{k}f(0) = 0, \; m \leq k \leq n-1 \right\}.
\end{equation}
 The two sets of boundary conditions are not equivalent because the index $k$ starts from $m$ rather than from $0$: for $k \geq m$, the expansion of $(-1/2 + D)^{k} f(0)$ brings in the lower-order boundary values $D^{k}(0)$ with $k < m$, which remains unconstrained.  Consequently, the present approach does not cover the dual space~\eqref{eqn: hn-mix-f-dual}; treating that case requires the Vandermonde determinant and is deferred to the next section. Meanwhile, for the domain~\eqref{eqn: dual-gen}, a straightforward calculation shows that the symbol takes the form
\begin{equation}
\label{eqn: tilde-resol-sym}
a(z) = \left[ \lambda (1 - z)^n - \sum_{k=0}^{n} \frac{a_k}{2^k}(1+z)^{k}(1 -z)^{n-k}  \right] \cdot \frac{1}{z^{m}},
\end{equation}
which has a pole of order $m$ at $z = 0$. Thus, the spectrum of the differential operator~\eqref{eqn: differential-operator} with domain~\eqref{eqn: dual-gen} is
\begin{align}
\sigma(L; \left( H^{n} \cap H^{m}_{ 0} \right)^{*} )  = &\left\{ \lambda = f(w) \in \mathbb{C} \big |~ \mathrm{Re}(w) = 0 \right\} \nonumber                         \\
                               & \cup        \left\{ \lambda = f(w) \in \mathbb{C} \big |~ \mathrm{Re}(w) < 0, \; \mathrm{and}\; N(\lambda - f(w)) \neq m \right\}.                                              \label{eqn: spectrum-hn-dual-0}
\end{align}
where $N(\lambda - f(w))$ denotes the number of zeros of $\lambda - f(w) = 0$ in the half-plane $\mathrm{Re} < 0$, counted with multiplicity.

%\begin{lemma}
%\label{lem: h1-0}
%Let $f \in L^2$. Then $f \in H_0^1$ if and only if $\hat{f} \in \mathcal{H}_{0}^{1}$. 
%\end{lemma}
%
%\begin{lemma}
%\label{lem: hn-0}
%Let $f \in L^2$. Then $f \in H_0^n$ if and only if $\hat{f} \in \mathcal{H}_{0}^{n}$. 
%\end{lemma}
%
%
%\begin{lemma}
%\label{lem: equiv-hn-0}
%Let $\lambda \in \mathbb{C}$. The following two equivalences holds:
%\begin{itemize}
%\item[(1)] $\hat{L} - \lambda I$ is Fredholm if and only if $(\hat{L} - \lambda I) (J^{\top} - J)^n$ is Fredholm.
%\item[(2)] $\hat{L} - \lambda I$ is invertible if and only if $(\hat{L} - \lambda I) (J^{\top}-I)^n$ is invertible.
%\end{itemize}
%\end{lemma}

\section{Spectral analysis under partial boundary conditions: $H^{n} \cap H_0^{m}$}
\label{sec: mixed}

In the first part of this section,  we show that our matrix-representation and Toeplitz-operator framework extends to the general intermediate case where the differential operator $L$ given in~\eqref{eqn: differential-operator} acts on the domain $H^n \cap H_0^m$ with $1 \leq m \leq n-1$, which corresponds to partial boundary conditions at the origin. The classical spectral theory in~\citet{edmunds2018spectral} does not cover this setting; previously, only the special case of the second-order advection-diffusion operator~\eqref{eqn: con-diff} on $H^2 \cap H_0^1$ had been resolved by~\citet[Theorem 3]{reddy1994pseudospectra}, whose proof relies on a numerical-range argument. We then show that our framework also covers the dual space~\eqref{eqn: hn-mix-f-dual} by incorporating a Vandermonde determinant argument. Together with the results established in~\Cref{sec: sobolev} and~\Cref{sec: dual}, this yields a single unified framework that characterizes both the  essential spectra and the spectra across all standard boundary conditions.

In the second part, to demonstrate the strength of our framework concretely, we apply these general results to the advection-diffusion operator~\eqref{eqn: con-diff}. Under the Dirichlet boundary, our theory recovers the celebrated spectral characterization of~\citet[Theorem 3]{reddy1994pseudospectra} on $H^2 \cap H_0^1$ as  an immediate corollary, without invoking the numerical range; it also yields the complete spectral picture under the Neumann boundary.

%===================================================================%
\subsection{Statement of the main theorems}
\label{subsec: main}

We first characterize the essential spectrum and the spectrum of the constant-coefficient differential operator on the intermediate Sobolev space as follows.
\begin{theorem}
\label{thm: main}
Let $L$ be the constant-coefficient differential operator defined in~\eqref{eqn: differential-operator}, with domain the intermediate Sobolev space $H^{n} \cap H^{m}_0$ and symbol $f(w)$ given by~\eqref{eqn: symbol-L}. Then, its essential spectrum is
\begin{equation}
\label{eqn: ess-spectrum-inter}
\sigma_{\mathrm{ess}}(L; H^n \cap H_0^m) = \left\{ f(w) \in \mathbb{C} \big |~ \mathrm{Re}(w) = 0 \right\},
\end{equation}
and its spectrum is 
\begin{align}
\sigma(L; H^{n} \cap H_0^m) = & \left\{ \lambda = f(w) \in \mathbb{C} \big |~ \mathrm{Re}(w) = 0 \right\}   \nonumber                         \\
                               & \cup    \left\{ \lambda = f(w) \in \mathbb{C} \big |~ \mathrm{Re}(w) > 0, \; \mathrm{and}\; N(\lambda - f(w)) \neq n- m \right\}.                                                        \label{eqn: spectrum-inter} 
\end{align}
\end{theorem}

\begin{proof}[Proof of~\Cref{thm: main}]
We divide the proof into four steps. 

\paragraph{Step 1: Sequence-space representation of the domain} We first show that the intermediate Sobolev space $H^{n} \cap H_0^m$ is isomorphic to its sequence-space counterpart $\mathcal{H}^{n} \cap \mathcal{H}_0^m$. By~\Cref{lem: iso-hn}, for any $f \in H^{n}$, there is a unique $\eta \in \ell^2$ such that $\hat{f} = (J - I)^{n}\eta$.  The partial boundary conditions
\[
f(0) = Df(0) = \cdots = D^{m-1} f(0) = 0
\]
are equivalent to 
\[
f(0) = \left( - \frac12 + D \right) f(0) = \cdots = \left( - \frac12 + D \right)^{m-1} f(0) = 0, 
\]
since each shifted derivative differs from the corresponding ordinary derivative only by a linear combination of lower-order derivatives. In the sequence representation, these conditions become
\[
[(J - I)^{n-1}\eta]_0 = [(J - I)^{n-2}\eta]_0 = \cdots =  [(J - I)^{n-m}\eta]_0 = 0. 
\]
Thus, the boundary conditions take the form
\begin{equation}
\label{eqn: inter-proof-1}
(J-I)^{-m} \hat{f} = (J - I)^{n-m}\eta  = (J^{\top})^{m} \xi, \quad \xi \in \mathcal{H}^{n-m},
\end{equation}
This characterizes the sequences corresponding to functions in $\mathcal{H}^{n} \cap H_0^m$ and gives the asserted identification.

\paragraph{Step 2: Reduction to a bounded operator on $\ell^2$} We next consider the invertibility of $(\lambda I - L):H^{n} \cap H_0^m  \rightarrow L^2$. Under the identification in Step 1, this is equivalent to the invertibility of $(\lambda I - \hat{L}):\mathcal{H}^{n} \cap \mathcal{H}_0^m \rightarrow \ell^2$.  Using the parametrization in~\eqref{eqn: inter-proof-1} , we may write the latter operator as $(\lambda I - \hat{L})(I-J^{\top})^{m}: \mathcal{H}^{n-m} \rightarrow \ell^2$. Parameterizing $\mathcal{H}^{n-m}$ in turn by $(J-I)^{n-m}$ gives the operator
\begin{equation}
\label{eqn: oper-T}
  (\lambda I - \hat{L})(I-J^{\top})^{m}(J-I)^{n-m}: \ell^2 \rightarrow \ell^2, 
\end{equation}
which is not a Topelitz operator in general. By contrast, $(J-I)^{(n-m)} \cdot   (\lambda I - \hat{L})(I-J^{\top})^{m}(J-I)^{n-m} \cdot  (J-I)^{- (n-m)} = (\lambda I - \hat{L}) (J-I)^{n} (J^{\top})^{m}$ is a Toeplitz operator. According to~\Cref{lem: toeplitz-prod}, we have 
\[
(J^{\top})^{m} (J - I)^{n-m} + H(z^{m}) H\left( \left( z - 1 \right)^{n-m}  \right)  =  (J - I)^{n-m} (J^{\top})^{m},
\]
where $H(z^{m}) H\left( \left( z - 1 \right)^{n-m}  \right)$ is a finite-rank operator because the range of $H(z^m)$ is contained in the span of the first m coordinate vectors. Thus, interchanging the two factors in this identity introduces only a finite-rank perturbation. In particular, the conjugated operator  $(J-I)^{(n-m)} \cdot   (\lambda I - \hat{L})(I-J^{\top})^{m}(J-I)^{n-m} \cdot  (J-I)^{- (n-m)} = (\lambda I - \hat{L}) (J-I)^{n} (J^{\top})^{m}$ extends to a bounded operator on $\ell^2$.

\paragraph{Step 3: Comparison of bijectivity on $\mathcal{H}^{n-m}$ and $\ell^2$} The operator~\eqref{eqn: oper-T} on $\ell^{2}$ is equivalent to its conjugate $(\lambda I - \hat{L})(J-I)^{n}(J^{\top})^m$ on $\mathcal{H}^{n-m}$.  Thus, the remaining question is whether the operator $(\lambda I - \hat{L})(J-I)^{n}(J^{\top})^m$ is bijective on $\mathcal{H}^{n-m}$ if and only if its bounded extension is bijective on $\ell^2$.   We define the subspace
\[
(J^{\top})^{m} \mathcal{H}^{n-m} = \{ \eta \in  \mathcal{H}^{n-m} |~ \eta = (J^{\top})^{m} \xi, \; \xi \in  \mathcal{H}^{n-m} \}.
\]
Then the desired equivalence reduces to showing that $ (\lambda I - \hat{L}) (J-I)^{n}: (J^{\top})^{m} \mathcal{H}^{n-m} \mapsto  \mathcal{H}^{n-m} $ is bijective if and only if $ (\lambda I - \hat{L}) (J-I)^{n}: (J^{\top})^{m} \ell^2 \mapsto  \ell^2 $  is bijective. 

Let $g(J) = (\lambda I - \hat{L}) (J-I)^{n}$, then its symbol is
\[
g(z) = \lambda (z-1)^{n} - \sum_{k=0}^{n} \frac{a_k}{2^k} (z+1)^{k} (z-1)^{n-k}.
\]
where the coefficients $a_k$ are those of the symbol $f$ given in~\eqref{eqn: symbol-L}. Observe that $g(z)$ and $(z-1)^{n-m}$ have no common zeros because $g(1) = - a_n \neq 0$; in other words, $g(z)$ and $(z-1)^{n-m}$ are coprime. By B\'{e}zout's identity, there exist polynomials $\gamma_1$ and $\gamma_2$ such that 
\begin{equation}
\label{eqn: coprime}
\gamma_1(z) g(z) + \gamma_2(z)(z-1)^{n-m} = 1.
\end{equation}
The key consequence is that, for any $x \in \ell^2$, $g(J)x \in \mathcal{H}^{n-m}$ implies $x \in \mathcal{H}^{n-m}$. Indeed, applying~\eqref{eqn: coprime} at $J$ gives 
\[
x= \gamma_1(J) g(J)x + \gamma_2(J)(J-I)^{n-m}x .
\]
Both terms on the right belong to $\mathcal{H}^{n-m}$: by definition, $\mathcal{H}^{n-m} = (J - I)^{n-m} \ell^2$, and polynomials in $J$ preserve this range. We also use the identity $\mathcal{H}^{n-m} \cap (J^{\top})^{m} \ell^2 =  (J^{\top})^{m} \mathcal{H}^{n-m}$. For the inclusion from left to right, if $x = (J^{\top})^{m} \xi \in \mathcal{H}^{n-m}$, then $\xi = J^{m} x \in \mathcal{H}^{n-m}$. The reverse inclusion follows from the definition of the subspace above.

First, suppose that $g(J): (J^{\top})^{m} \ell^2 \mapsto  \ell^2 $ is injective. Its restriction to $(J^{\top})^{m} \mathcal{H}^{n-m}$ is injective.  To prove surjectivity, let $y \in \mathcal{H}^{n-m}$ and choose the unique $x \in (J^{\top})^{m} \ell^2$ such that $g(J)x = y$. The consequence of Bézout’s identity established above gives $x \in \mathcal{H}^{n-m}$. The intersection identity then gives $x \in (J^{\top})^{m} \mathcal{H}^{n-m} $, as required.

Conversely, suppose that $g(J): (J^{\top})^{m} \mathcal{H}^{n-m} \mapsto  \mathcal{H}^{n-m}$ is bijective. If $x \in (J^{\top})^m \ell^2$ satisfies $g(J)x = 0$, the same two identities imply that $x \in (J^{\top})^{m} \mathcal{H}^{n-m} $. Injectivity on this smaller space gives $x=0$. To prove surjectivity, we first show that the unrestricted operator $g(J): \ell^2 \mapsto \ell^2$ is surjective. Let $y \in \ell^2$. Since $(J-I)^{n-m}y \in \mathcal{H}^{n-m}$, there exists $x \in (J^{\top})^m \mathcal{H}^{n-m}$ such that $g(J)x = (J-I)^{n-m}y$. B\'{e}zout's identity now gives 
\[
y =\gamma_1(J) g(J) y+ \gamma_2(J) (J-I)^{n-m} y = g(J) \left( \gamma_1(J)  y + \gamma_2(J)x  \right).
\]
It remains to impose the constraint on the domain. The subspace $(J^{\top})^{m} \ell^2$ is closed and has codimension $m$ in $\ell^2$. Consequently, its sum with $\mathrm{Ker}[g(J)]$ is closed: modulo $(J^{\top})^{m} \ell^2$,  this sum is a subspace of a finite-dimensional space. Since the unrestricted operator $g(J)$ is a bounded surjection, it induces an isomorphism from $\ell^2 / \mathrm{Ker}[g(J)]$ onto $\ell^2$.   It follows that $g(J)[(J^{\top})^m \ell^2]$ is closed in $\ell^2$.  This range contains $\mathcal{H}^{n-m}$ by the assumed surjectivity on the smaller space. Since $\mathcal{H}^{n-m}$ is dense in $\ell^2$, the range is all of $\ell^2$. This proves the desired equivalence.

\paragraph{Step 4: Spectral theory of Topelitz operators}  By the equivalence established above and~\Cref{lem: bound-inverse}, it suffices in the final step to analyze the Toeplitz operator $(\lambda I - \hat{L})(J-I)^{n} (J^{\top})^{m}$ on $\ell^2$, whose symbol is 
\begin{equation}
\label{eqn: symbol-mix-1}
a(z) = \left[ \lambda (1 - z)^n - \sum_{k=0}^{n} \frac{a_k}{2^k}(1+z)^{k}(1 -z)^{n-k}  \right] \cdot \frac{1}{z^{n-m}}.
\end{equation}
Applying~\Cref{lem: bottcher-1-9} and~\Cref{lem: bottcher-1-11} to the symbol~\eqref{eqn: symbol-mix-1} ,  we conclude that the essential spectrum is given by~\eqref{eqn: ess-spectrum-inter} and the spectrum is given by~\eqref{eqn: spectrum-inter}. 
\end{proof}

Next, we characterize the essential spectrum and the spectrum of the constant-coefficient differential operator on the dual space $H^{n} \cap H^m_0$. The resulting spectra coincide with those in~\eqref{eqn: spectrum-hn-dual-0}, but the proof requires a Vandermonde determinant argument in addition to the techniques used in the proof of~\Cref{thm: main}.

\begin{theorem}
\label{thm: main-dual}
Let the constant-coefficient differential operator $L$ defined in~\eqref{eqn: differential-operator}, acting on the dual space $H^{n} \cap H^m_0$, and let  $f(w)$ is its symbol given by~\eqref{eqn: symbol-L}. Then, its essential spectrum is
\begin{equation}
\label{eqn: ess-spectrum-inter-dual}
\sigma_{\mathrm{ess}}(L; (H^n \cap H_0^m)^{*}) = \left\{ f(w) \in \mathbb{C} \big |~ \mathrm{Re}(w) = 0 \right\},
\end{equation}
and its spectrum is 
\begin{align}
\sigma(L; (H^{n} \cap H_0^m)^*) = & \left\{ \lambda = f(w) \in \mathbb{C} \big |~ \mathrm{Re}(w) = 0 \right\}    \nonumber                         \\
                               & \cup  \left\{ \lambda = f(w) \in \mathbb{C} \big |~ \mathrm{Re}(w) > 0, \; \mathrm{and}\; N(\lambda - f(w)) \neq m \right\}.                                                         \label{eqn: spectrum-inter-dual} 
\end{align}
\end{theorem}

\begin{proof}[Proof of~\Cref{thm: main-dual}]
We first show that the sequence-space counterpart of $(H^n \cap H_0^m)^{*}$ given in~\eqref{eqn: hn-mix-f-dual} is
\begin{equation}
\label{eqn: hn-mix-f-dual-squence}
(\mathcal{H}^{n} \cap \mathcal{H}_0^m)^*= \left\{ \hat{f} \in \ell^2 \big |~ (J+I)^{m}(J-I)^{-n} \hat{f} = (J^{\top})^{n-m} (J + I)^m \xi, \; \forall \xi \in \ell^{2} \right\}.
\end{equation}
Similarly, applying the identity~\eqref{eqn: xi-0} to the boundary condition
\[
D^{n-1} f(0) = D^{n-2} f(0) = \cdots = D^{m} f(0) = 0,
\]
we obtain the equivalent sequence representation
\begin{equation}
\label{eqn: hn-mix-f-dual-squence-boundary}
\left[ (J + I)^{n-1} \xi \right]_0 = \left[ (J-I) (J + I)^{n-2} \xi \right]_0 = \cdots = \left[ (J-I)^{n-m-1} (J + I)^{m} \xi \right]_0  =   0. 
\end{equation}
Setting $\eta = (J + I)^{m } \xi $, we can rewrite~\eqref{eqn: hn-mix-f-dual-squence-boundary} as
\begin{equation}
\label{eqn: hn-mix-f-dual-squence-boundary-1}
\left[ (J + I)^{n-m-1} \eta \right]_0 = \left[ (J-I) (J + I)^{n-m- 2} \eta \right]_0 = \cdots = \left[ (J-I)^{n-m-1} \eta \right]_0  =   0.
\end{equation}
In contrast to~\eqref{eqn: homo-bdy-equiv}, where the associated coefficient matrix is upper triangular and induction immediately implies that the first $n$ components vanish, the coefficient matrix in~\eqref{eqn: hn-mix-f-dual-squence-boundary-1} is not upper triangular in general. We instead prove that it is invertible using the Vandermonde determinant.  From~\eqref{eqn: hn-mix-f-dual-squence-boundary-1}, the coefficient matrix $A$ satisfies 
\begin{equation}
\label{eqn: coefficient-matrix-mix-dual}
A \left( \begin{array}{l} 1 \\ z \\ \vdots \\ z^{n-m-1}\end{array} \right)  = \left( \begin{array}{l} (z+1)^{n-m-1} \\ (z-1)(z+1)^{n-m-2} \\ \qquad \vdots \\ (z-1)^{n-m-1} \end{array} \right) = (z+1)^{n-m-1} \left( \begin{array}{l} 1 \\ w \\ \vdots \\ w^{n-m-1} \end{array} \right) ,
\end{equation}
where $w = (z-1)/(z+1)$ is a fractional linear transformation. Choosing distinct values $z_k$ for $k=1, \ldots, n$ from the unit circle with $z=-1$ removed yields distinct values $w_k$, allowing us to assemble~\eqref{eqn: coefficient-matrix-mix-dual} into the matrix form
\begin{align*}
& A \left( \begin{array}{llll} 
    1            &    1            & \cdots     & 1           \\  
    z_1        &     z_2       & \cdots      & z_n       \\
    \vdots    &    \vdots    &\ddots       & \vdots   \\
    z_1^{n-m-1}  & z_2^{n-m-1}  & \cdots & z_n^{n-m-1} 
    \end{array} \right) \\ & = \left( \begin{array}{llll} 
(z_1+1)^{n-m-1} &  &  &  \\
 & (z_2+1)^{n-m-1} &  &  \\
 &  & \ddots &  \\
 &  &  & (z_n+1)^{n-m-1}
\end{array} \right)    \left( \begin{array}{llll} 
    1            &    1            & \cdots     & 1           \\  
    w_1        &     w_2       & \cdots      & w_n       \\
    \vdots    &    \vdots    &\ddots       & \vdots   \\
    w_1^{n-m-1}  & w_2^{n-m-1}  & \cdots & w_n^{n-m-1} 
    \end{array} \right).
\end{align*}
By the Vandermonde determinant formula, it follows that $\det(A) \neq 0$, which establishes the isomorphism in~\eqref{eqn: hn-mix-f-dual-squence}.

Next, for $\lambda \neq a_0 = f(0)$, the operator $(\lambda I - \hat{L}): (\mathcal{H}^{n} \cap \mathcal{H}_0^m)^* \rightarrow   \ell^2$ is equivalent to $(\lambda I - \hat{L})(J - I)^{n} (J^{\top})^{n-m}: (J+I)^{m}\ell^2 \rightarrow (J+I)^{m}\ell^2$. Following the same procedure as in Step-2 --- Step-4 of the proof of~\Cref{thm: main} for $\lambda \neq a_0$, we arrive at the symbol~\eqref{eqn: tilde-resol-sym}. Finally, by~\Cref{lem: close-spectrum},  taking the closure shows that $\lambda = a_0$ belongs to the essential spectrum, which confirms that the essential spectrum and the spectrum are given by~\eqref{eqn: ess-spectrum-inter-dual} and~\eqref{eqn: spectrum-inter-dual}, respectively.

\end{proof}

\subsection{Application to the advection-diffusion operator}
\label{subsec: cd-oper}

We now apply~\Cref{thm: main}, the spectral characterizations of the differential operator on the intermediate Sobolev space $H^{n} \cap H^{m}_0$, to the advection-diffusion operator under the Dirichlet boundary condition; this explains the phenomenon observed in~\Cref{subsubsec: cd-diff}. Then, we apply~\Cref{thm: main-dual}, the corresponding characterization on the dual space $(H^{n} \cap H^{m}_0)^*$, to the same operator under the Neumann boundary condition and obtain its spectrum.

%=========================================================%
\paragraph{The advection-diffusion operator with Dirichlet boundary}
Recall that the advection-diffusion operator $A$ specified in~\eqref{eqn: con-diff} has the symbol ~\eqref{eqn: symbol-cd}.  Under the Dirichlet boundary condition~\eqref{eqn: dirichlet},~\Cref{thm: main} shows that its essential spectrum is
\begin{equation}
\label{eqn: ess-spectrum-ad-dirchlet}
\sigma_{\mathrm{ess}}(A; H^2 \cap H_0^1) = \left\{ f(w) \in \mathbb{C} \big |~ \mathrm{Re}(w) = 0 \right\}.
\end{equation}
On the imaginary axis, $w = i\xi$ with $\xi \in \mathbb{R}$, so the essential spectrum~\eqref{eqn: ess-spectrum-ad-dirchlet} is the parabola
\begin{equation}
\label{eqn: ess-spectrum-ad-dirchlet-1}
\sigma_{\mathrm{ess}}(A; H^2 \cap H_0^1) = \left\{ - \xi^{2} + i\xi \in \mathbb{C} \big |~ \xi \in \mathbb{R} \right\},
\end{equation}
which is the curve shown in~\Cref{subsubsec: cd-diff}.  In fact, the symbol maps the line, $w=-1 + i\xi$ with $\xi \in \mathbb{R}$, onto the same parabola, traversed in the reverse direction. Indeed, 
\[
f(-1+i\xi) = (-1+i\xi)^2 + (-1+i\xi)= -\xi^2 - i\xi 
\]
and hence
\begin{equation}
\label{eqn: ess-spectrum-ad-dirchlet-2}
\sigma_{\mathrm{ess}}(A; H^2 \cap H_0^1) = \left\{ - \xi^{2} - i\xi \in \mathbb{C} \big |~ \xi \in \mathbb{R} \right\}.
\end{equation}
This explains why the two lines in~\Cref{fig: two-line}  trace the essential spectrum in opposite directions. Next,~\Cref{thm: main} gives
\begin{equation}
\label{eqn: spectrum-ad-dirchlet} 
\sigma(A; H^{2} \cap H_0^1) \setminus \sigma_{\mathrm{ess}}(A; H^2 \cap H_0^1) = \left\{ \lambda = f(w) \in \mathbb{C} \big |~ \mathrm{Re}(w) > 0 \; \mathrm{and}~ N(\lambda - f(w)) \neq 1 \right\}. 
\end{equation}
Let $w_1$ and $w_2$ be the roots of its characteristic equation $w^2 + w - \lambda = 0$. By~\eqref{eqn: spectrum-ad-dirchlet}, the two roots must lie in the same half-plane, either both in the left half-plane or both in the right half-plane; the case of one root in each is excluded. Since $w_1 + w_2 = -1$, the two roots cannot both lie in the right half-plane, so both lie in the left half-plane. Consequently, $-1 < \mathrm{Re}(w_k) < 0$ for $k=1,2$, that is 
\begin{equation}
\label{eqn: spectrum-ad-dirchlet} 
\sigma(A; H^{2} \cap H_0^1) \setminus \sigma_{\mathrm{ess}}(A; H^2 \cap H_0^1) = \left\{ \lambda = f(w) \in \mathbb{C} \big |~ -1 <  \mathrm{Re}(w) < 0\right\}.
\end{equation}
Together with~\eqref{eqn: ess-spectrum-ad-dirchlet-1} and~\eqref{eqn: ess-spectrum-ad-dirchlet-2}, this accounts for the spectrum shown in~\Cref{fig: two-line} and completes the characterization of the spectrum of the advection-diffusion operator under the Dirichlet boundary condition.

%=========================================================%
\paragraph{The advection-diffusion operator with Neumann boundary}
For the advection-diffusion operator $A$ specified in~\eqref{eqn: con-diff}, the Neumann boundary condition is
\begin{equation}
\label{eqn: neumann}
Du(0) = 0,
\end{equation}
which requires the derivative to vanish at the boundary, in contrast to the Dirichlet boundary condition~\eqref{eqn: dirichlet}. Indeed, For $n=2$ and $m=1$,~\eqref{eqn: hn-mix-f-dual-squence} gives the dual space
\[
(\mathcal{H}^{2} \cap \mathcal{H}_0^1)^*= \left\{ \hat{f} \in \ell^2 \big |~ (J+I)(J-I)^{-2} \hat{f} = J^{\top} (J + I) \xi, \; \forall \xi \in \ell^{2} \right\}.
\]
By~\Cref{thm: main-dual},  the essential spectrum on this space coincides with that on $H^2\cap H_0^1$:
\begin{equation}
\label{eqn: ess-spectrum-ad-dirchlet-neumann}
\sigma_{\mathrm{ess}}(A; (H^2 \cap H_0^1)^{*}) = \sigma_{\mathrm{ess}}(A; H^2 \cap H_0^1) = \left\{ - \xi^{2} \pm i\xi \in \mathbb{C} \big |~ \xi \in \mathbb{R} \right\},
\end{equation}
Similarly, since $n=2$ and $m=1$ give $n-m = m = 1$, the spectrum also coincide:
\begin{equation}
\label{eqn: spectrum-ad-dirchlet-neumann} 
\sigma(A; (H^{2} \cap H_0^1)^*) = \sigma(A; H^{2} \cap H_0^1) = \left\{ \lambda = f(w) \in \mathbb{C} \big |~ -1\leq  \mathrm{Re}(w) \leq 0 \right\}.
\end{equation}

\section{Conclusion and future work}
\label{sec: conclu}

In this study, we have characterized both the essential spectrum and the spectrum of constant-coefficient differential operators on the half-line with the domains $H^n$, $H^n_0$, and the intermediate spaces $H^n \cap H_0^m$ together with their duals, by means of an orthogonal decomposition and the spectral theory of banded Toeplitz operators. This framework also leads naturally to numerical computation: truncating the basis to its first $N$ elements yields finite-dimensional approximations $A_N$ of the operator $A$, whose pectral properties can then be investigated as $N \rightarrow \infty$. For nonnormal operators, however, the spectrum alone does not adequately characterize the behavior of the operator, whereas the pseudospectrum provides a more complete description. Moreover, spectral convergence is not guaranteed under finite-dimensional truncation: in general $\sigma(A_N) \nrightarrow \sigma(A) $ as $N \rightarrow \infty$.~\citet{reddy1993pseudospectra} investigated the pseudospectrum on the finite interval $[0, d]$ and consider the limit as $d \rightarrow \infty$. This approach, however, appears to encounter an intrinsic difficulty. On the finite interval, only some of the derivatives are required to vanish at the boundary $x=d$, whereas on the half-line,  the function and all its derivatives up to order $n-1$ at infinity. This discrepancy raises the question of whether the finite-interval approximation faithfully captures the pseudospectral properties of the operator on the half-line. In our forthcoming work, we will characterize the pseudospectrum of the constant-coefficient differential operator on the half-line and establish the convergence of the pseudospectra of its finite-dimensional truncations, that is, $\sigma_{\varepsilon}(A_N) \rightarrow \sigma_{\varepsilon}(A) $ as $N \rightarrow \infty$. We also hope to derive numerical error estimates for this approximation in terms of $N$. Furthermore, random perturbation methods offer an efficient means of approximating pseudospectra~\citep{trefethen2005spectra}.  For the constant-coefficient differential operator on the half-line, however, the resolvent involved is in fact a generalized resolvent, and the corresponding pseudospectral condition takes the form
\[
\left\| \left[ (\lambda I - \hat{L}) (J - I)^{n} (J^{\top})^{n-m}  \right]^{-1} \right \| \geq \frac{1}{\varepsilon}.
\]
Consequently, direct random perturbations of the operator do not, in general, yield the desired pseudospectrum; an appropriate scaling of the perturbations is required. An interesting direction for future research is therefore to determine how suitably scaled random perturbations can characterize the pseudospectrum in this setting. A further direction is to develop a theoretical and numerical framework for the pseudospectral analysis of randomly perturbed operators, building on the work of~\citet{gai2025pseudospectral} on random perturbations of Toeplitz matrices.

A natural extension of the present work is to consider differential operators with variable coefficients, which constitute an important class of nonnormal operators. Two classical examples are the Ginzburg–Landau operator with spatially varying coefficients~\citep{cossu1997global},
\[
L_h u = h^2 D^2u + h Du + \left( \frac14 - x^2 \right)u,
\]
and the non-self-adjoint Schr\"odinger operator~\citep{davies1999a, davies1999b},
\[
A_h u = - h^2 D^2 u + ix^2 u.
\]
With respect to a suitably scaled orthonormal basis of $L^2(\mathbb{R})$ consisting of Hermite functions, both operators admit infinite-dimensional banded matrix representations closely related to the twisted Toeplitz matrices discussed in~\citet{trefethen2005spectra}. However, a systematic spectral and pseudospectral theory of the corresponding infinite-dimensional twisted Toeplitz operators remains to be developed. Building on the classical spectral theory of banded Toeplitz operators~\citep{bottcher2005spectral} and drawing on the work of~\citet{trefethen1999computation} and~\citet{trefethen2004wave}, we aim to develop a unified spectral and pseudospectral theory of twisted Toeplitz operators and derive quantitative error estimates for their numerical approximations. More broadly, the interplay between numerical linear algebra and the spectral theory of nonnormal differential operators, as explored by~\citet{zworski2002numerical}, remains an important direction for further investigation.  Furthermore, developing a pseudospectral theory based on matrix representations with respect to orthogonal bases may provide a promising approach to characterizing the pseudospectral behavior of the classical Orr-Sommerfeld operator~\citep{reddy1993pseudospectra}.  Such an approach may, in turn, shed light on the mechanisms underlying transient growth and its role in the transition to turbulence~\citep{hristova2002transient}. 

%\begin{itemize}
%\item pseudospectrum
%\item random perturbation
%\item Orr-Sommerfeld
%\end{itemize}

%we establish the essential spectrum and the spectrum theory for the constant-coefficient differential operator on the half line with all kinds of boundary conditions via the orthogonal decomposition and the spectral theory of banded Toeplitz operators.  Based on this framework, we can from the finite basis transection to approximate infinity, note them $A_N$, $A_N $ with $N \rightarrow \infty$.  For the nonnromal operators, we know the spectrum does not characterize its behavior, is the pseudospectrum to characterize the behavior. moreover, the spectrum from the finite approximating to infinity is not continuous, $\sigma(A_N) \nrightarrow \sigma(A) $.~\citet{reddy1993pseudospectra} show the finite interval $[0, d]$ with $d \rightarrow \infty$, the pseudospectral spectrum, there looks an intrinstic problem, it requires some derivatives are zero at the  boundary at $x = d$, but for infinite interval $d = \infty$, all the derivatives are always zero. This looks contradiction. In our forthcoming work, we will show the pseudospectrum for the  constant-coefficient differential operator, and from the finite $A_N$ approximate to infinty,  $\sigma_{\varepsilon}(A_N) \rightarrow \sigma_{\varepsilon}(A) $, and moreover, probably shows the numerical error estimate from $N \rightarrow \infty$. 

\section*{Acknowledgements}
This work was partially supported by SIMIS (startup fund and Grant No. SIMIS-ID-2025-CL) and by the NSFC (Grant No. 12241105). %This project was partially supported by the startup fund from SIMIS.

\bibliographystyle{abbrvnat}
\bibliography{ref}

\end{document}